\documentclass[12pt]{article}
\usepackage[affil-it]{authblk}
\usepackage{amsmath,amsfonts, amsthm, amssymb}
\usepackage{microtype}
\usepackage{graphicx}
\usepackage{bbm}
\usepackage{esint}

\usepackage{amsrefs} 
\usepackage{hyperref}
\usepackage{xcolor}
\usepackage{fullpage}

\newcommand{\mcal}[1]{{\mathcal{#1}}}

\newcommand{\Id}{\operatorname*{Id}}

\newtheorem{theorem}{Theorem}
\newtheorem{proposition}[theorem]{Proposition}
\newtheorem{lemma}[theorem]{Lemma}

\newtheorem{definition}[theorem]{Definition}
\newtheorem{rem}[theorem]{Remark}

\title{On the Wave Kinetic Dynamics of the  \\ Benjamin–Ono Equation}
\author{Yvonne Alama Bronsard, Felipe Hernández, Gigliola Staffilani}
\date{\today}

\begin{document}

\author{
Yvonne Alama Bronsard%
\thanks{Nantes Université, CNRS, Laboratoire de Mathématiques Jean Leray, F-44000 Nantes, France, 
\texttt{yvonne.alamabronsard@univ-nantes.fr}},\  
Felipe Hern\'andez%
\thanks{Department of Mathematics, Penn State University, State College, PA 16802, USA,
\texttt{felipeh@psu.edu}}\ ,
Gigliola Staffilani%
\thanks{Department of Mathematics, Massachusetts Institute of Technology, 77 Massachusetts Avenue, Cambridge, MA 02139, USA,
\texttt{gigliola@mit.edu},}
}

\maketitle

\begin{abstract}
In
sufficiently high dimension, numerous achievements have been obtained in the wave kinetic description of weakly nonlinear dispersive PDEs, up to the desired kinetic timescale $T_{\rm kin} \sim \epsilon^{-2}$, where $\epsilon$ measures the strength of the nonlinearity. By contrast, the one-dimensional setting presents severe combinatorial obstructions, leading to the divergence of Feynman diagrams on timescales much shorter than the expected kinetic time $T_{\rm kin}$. In this paper, we study the Benjamin--Ono equation, a prototypical 1D integrable model, for random initial data in the kinetic regime. We bypass these combinatorial bottlenecks by introducing a novel approach that combines the complete integrability of the system---specifically a remarkable explicit formula recently found by G\'erard---with a geometric treatment of iterated integrals and tools from random matrix theory. We establish $L^2$ error bounds in expectation, on the difference between the nonlinear evolution and the linear flow all the way up to the kinetic timescale~$T_{\rm kin}$, modulo logarithmic factors. Furthermore, our analysis does not require a prescribed relationship between the size $N$ of the domain and the strength~$\epsilon$ of  the nonlinearity, yielding bounds that hold uniformly across all scaling laws in the kinetic regime. 
To our knowledge, this provides the first rigorous characterization of wave kinetic dynamics for a one-dimensional integrable PDE up to these physically relevant timescales.
\end{abstract}

\section{Introduction}

Wave kinetic theory (WKT) is an actively growing area of research focused on the rigorous derivation of effective macroscopic equations from microscopic wave dynamics.
More precisely, the theory is  interested in the statistical description of wave interactions in the kinetic limit, where the number of waves $N$ tends to infinity and the nonlinear interaction strength $\epsilon$ tends to 0.
The central objective, and the primary challenge, is to study these effective dynamics up to the
 {\it kinetic (or Van Hove) timescale}
\[
T_{\rm kin} \sim \frac{1}{\epsilon^2}.
\]
This timescale is of fundamental importance as it represents the threshold at which random nonlinear interactions accumulate; as such, reaching $T_{
\rm kin}$ is a critical benchmark for a rigorous kinetic theory.
In this work, we pursue this direction in the one-dimensional setting by investigating a prototypical integrable model.

\subsection{The Benjamin--Ono equation}
The equation under consideration is the Benjamin--Ono equation on the torus of size $N \in \mathbb{N}$
\begin{equation}
\label{eq:BO}\tag{BO}
\partial_t u(t,x) = \partial_x \left( |D| u - \epsilon u^2 \right)(t,x), \quad x \in \mathbb{T}_{N} = [-N\pi, N\pi],
\end{equation}
\renewcommand*{\theHequation}{notag.\theequation}%
where $u(t,x)\in \mathbb{R}$ is a real-valued solution, $D = \frac{1}{i}\frac{d}{dx}$ and $|D|$ is defined in Fourier space as
\[
\widehat{|D|f}(k) = \frac{|k|}{N} \widehat{f}(k), \quad f\in L^2(\mathbb T_{N}).
\]
This model describes  long internal waves in deep stratified fluids, see Paulsen \cite{P24-BO} for a rigorous derivation. For a recent survey of known results and open challenges we refer
to the book of Klein--Saut \cite{KS-book-BO}*{Chapter 3}, and the references therein.

{\bf The initial data.} We consider the random initial data
\begin{equation}
\label{eq:id}
u_0(x) = \sum_{k\in \mathbb{Z}} \eta_k \, \phi(k/N)\, \frac{e^{ikx/N}}{\sqrt{2\pi N}},
\end{equation}
where $\phi\in C^0(\mathbb{R})$ is compactly supported in $[-1,1]$, $\eta_0=0$,
$(\eta_k)_{k\in \mathbb N}$ are i.i.d according to the standard complex normal law,
and $\eta_{-k}=\overline{\eta_{k}}$ so that $u_0$ is real-valued.

\begin{rem}[Zero-mean condition]\label{rem:zero-mean}
Let $H^s_0(\mathbb{T}_N)$ denote the subspace of $H^s(\mathbb{T}_N)$ consisting of functions with zero mean.
As the mean value $c = \fint_{\mathbb{T}_N} u dx$ is a conserved quantity for \eqref{eq:BO}, we have by Galilean symmetry that $\tilde u (t,x) = u(t, x+2\epsilon ct) - c$ is also solution of \eqref{eq:BO}. Hence,
we can enforce the
condition that the solution belongs to $H^s_0$, and without loss of generality we choose the initial mean $\eta_0 = 0$.
\end{rem}

{\bf Global well-posedness in Sobolev spaces.} Although by definition of $u_0$, the solutions considered here are arbitrarily smooth, we include the following brief discussion on the recent evolution of the well-posedness theory for the equation, as it motivates the use of integrability techniques.

A series of results has addressed the well-posedness of the \eqref{eq:BO} equation, motivated by the goal of lowering the well-posedness threshold towards the critical Sobolev regularity $s=-1/2$. A major challenge is that the flow map is not uniformly continuous at such low regularities \cite{gerard2022analytic}, and hence semilinear arguments do not directly apply. By exploiting the complete integrability of the equation, the work of Gérard--Kappeler--Topalov \cite{gerard2023sharp} concludes the question of well-posedness on the circle. The authors show global well-posedness (GWP) in $H^s(\mathbb{T})$ for $s>-1/2$, and ill-posedness otherwise. We also refer to the work of Killip–Laurens–Vi\c san \cite{killip2024sharp}, who obtain sharp GWP results for \eqref{eq:BO} on both the line $\mathbb{R}$ and the circle $\mathbb{T}$.
\newline

To put our work in context, we first review existing results on wave kinetic theory for nonlinear dispersive PDEs and discuss the challenges that arise in one dimension. A more detailed discussion of some of these works follows after the statement of our main results.

\subsection{Background and motivation: the wave kinetic theory}\label{eq:WKliterature}

 Central to this theory is the wave kinetic equation (WKE),
an effective PDE that provides a statistical description of wave interactions, mirroring the role of the Boltzmann equation in the kinetic theory of gases \cite{Lan75, GST13}.
In particular, the WKE describes how the energy spectrum of the waves evolves in the kinetic limit.

The derivation of such kinetic equations traces its origins to Peierls' foundational work in solid-state physics \cite{Pei29}. The framework was subsequently developed by Hasselmann for ocean gravity waves \cite{Has62} and Zakharov for plasmas \cite{Zak68}. Today, wave turbulence theory is widely used to model energy cascades and out-of-equilibrium thermodynamics across various dispersive wave systems \cite{ZLF92, Naz11}. The mathematical study of these frequency cascades continues to motivate the analysis of both statistical frameworks and reduced models \cite{MMT97, CF25}.

The rigorous justification of WKEs has seen remarkable progress recently. These works, which we discuss below, require a scaling law describing how the two limits in $N$ and $\epsilon$ are taken. Namely, the relevant kinetic scaling law corresponding to a weak nonlinearity is~$\epsilon = N^{-\gamma}$, with $\gamma \in (0,1]$, see \cite{DH23_fullrange}.
We begin by discussing the first results in this direction, which were achieved for semi-linear models in dimensions $d\ge 2$.

First and foremost, for the cubic nonlinear Schr{\"o}dinger equation (NLS) in dimensions at least two, rigorous wave kinetic results were initially established by Lukkarinen--Spohn~\cite{LS11} at equilibrium, on the lattice $\mathbb{Z}^d$, then for deterministic initial data by Faou--Germain--Hani \cite{FGH16} and Buckmaster--Germain--Hani--Shatah \cite{BGHS18_det}. In the randomized and homogeneous setting, a sequence of breakthroughs progressively extended the validity of the derivation toward the kinetic timescale $T_{\rm kin}$. The derivation was first achieved up to $T_{\rm kin}^{1/2}$ by Buckmaster--Germain--Hani--Shatah \cite{BGHS21_rand}, and subsequently pushed to $T_{\rm kin}^{1-\delta}$ for certain scaling laws by Deng--Hani \cite{DH21_Forum} and Collot--Germain \cite{CG20}. These advancements culminated in the works of Deng and Hani, who successfully established the full derivation up to the kinetic timescale $T_{\rm kin}$, in dimensions $d \ge 3$ \cite{DH23_Invent}, and even over arbitrarily long time intervals \cite{DH23_Mem}.
Beyond NLS, important progress has also been achieved for other nonlinear dispersive PDEs. This includes a recent derivation for a Klein--Gordon system by de Suzzoni--Stingo--Touati \cite{dSST25}, as well as models with stochastic forcing, namely KdV-type equations by Staffilani--Tran \cite{ST21} and NLS systems by Grande--Hani \cite{GH24}.
All of these rigorous results are confined to dimensions at least two.

By contrast, the one-dimensional setting, which for NLS entails {\it integrability}, is significantly less analyzed.
This gap may stem from the widely held empirical belief that integrable systems admit trivial kinetic descriptions, as the collision integral is expected to vanish identically on the resonance manifold  \cite{ZLF92, Zak99}.
For example, in the cubic 1D NLS, the 4-wave resonance manifold is restricted to the trivial interactions $\{ \xi, \xi_2\} = \{ \xi_1, \xi_3\}$ yielding a trivial collision integral.

However, recent developments have begun to challenge this view, renewing interest in the wave kinetic theory of integrable PDEs. In particular, Kolluru--Krstulovic--Newell--Nazarenko~\cite{KKNN26}  formally derive a non-trivial WKE for the integrable Kadomtsev-Petviashvili I (KP-I) equation, a model for anisotropic
shallow-water waves and acoustic modes in two-dimensional Bose-Einstein condensates. 
These developments highlight a crucial point: integrability does not necessarily preclude the existence of a wave kinetic description, but rather necessitates a more precise understanding of how the conserved quantities, and potentially non-local interactions, manifest in the kinetic limit, and over what appropriate timescales.

Rigorously justifying the kinetic theory for integrable PDEs is therefore a
fundamental step toward understanding their statistical behavior and what
theoretical framework captures it.
Moreover, this setting offers a substantial advantage for simulating wave
turbulence and energy cascade phenomena, since numerical approximations based on the
integrable structure of the equation are considerably more accurate and efficient over long
timescales, as recently demonstrated for \eqref{eq:BO} in \cite{ABCD-26, AL26}
and for a class of perturbations of \eqref{eq:BO} in \cite{ABCM26}.

{\bf Wave kinetic theory for one-dimensional PDEs.} The first rigorous treatment of one-dimensional wave kinetics is due to Vassilev \cite{V-25}, who studied the kinetic limit under various scaling laws for the one-dimensional Majda--McLaughlin--Tabak (MMT) equations \cite{MMT97}, which include the 1D NLS equation. The author obtained rigorous bounds on the expected wave spectrum up to the subcritical timescale $T \sim T_{\rm kin}^{5/8^{-}}$, see Section \ref{sec:main-res} below for a detailed discussion. The proof techniques in that work follow the iterative diagrammatic approach employed in all the higher-dimensional works \cite{DH21_Forum, CG20, DH23_Invent, DH23_Mem, dSST25, ST21, GH24}: the solution is expanded into iterates encoded by Feynman diagrams and the proof is reduced to a counting problem on these pairings. However, \cite{V-25} shows that the one-dimensional setting presents a significant challenge using this approach, leading to the divergence of some of the Feynman diagrams {\it on timescales much shorter than the expected kinetic time $T_{\rm kin}$}, restricting the results to the aforementioned subcritical regimes.
We also refer to the works of Deng--Ionescu--Pusateri~\cite{DIP25b}, in the context of gravity waves and Vassilev--Wu \cite{VW-26} for the $\beta$-FPUT system, which encounter the same highly non-trivial combinatorial obstructions in 1D settings.
Thus, pushing the rigorous theory to the kinetic timescale $T_{\rm kin}$ in one dimension requires novel methods.
This is exactly the goal of this paper, which uses the integrable structure of the BO equation to bypass these combinatorial bottlenecks.

\begin{rem}[Integrable Turbulence]
It is important to distinguish our framework from the study of ``integrable turbulence''. While both deal with the statistical properties of integrable PDEs, integrable turbulence generally studies strongly nonlinear soliton gas states governed by kinetic equations for ensembles of solitons; see~\cite{Agafontsev2015, Suret2024} and references therein, as well as~\cite{Girotti2021} for a first rigorous mathematical study. Our work, conversely, focuses on the weakly nonlinear regime to describe the statistical evolution of free dispersive waves.
\end{rem}

{\bf Novel integrability techniques and probabilistic operator bounds.} Rather than employing Feynman diagram expansions and combinatorial estimates, we exploit the integrable structure of the \eqref{eq:BO} equation by leveraging the {\it explicit formula} discovered by Gérard \cite{G-23}, suitably iterating it to obtain a Dyson series for the operators appearing in the formula.  We then obtain a new formula for the $j$-th iterate in the Dyson series, by exploiting the commutation relations among these operators. This allows us to recast the nonlinear dynamics into the evolution of linear operators on the Hardy space, enabling the application of techniques from {\it random matrix theory}.
Namely, we take full advantage of the tail bounds obtained by Black, Drogin and the second author \cite {BDH-25} for the linear Schr\"odinger equation with a random potential on $\mathbb{Z}^d$ or $\mathbb{R}^d$,  adapting their geometric decomposition of iterated integrals and probabilistic bounds to the operators appearing in our new formula.
By combining these two sets of techniques, we obtain our main results, presented in Section \ref{sec:main-res}. We then introduce the remarkable explicit formula in Section \ref{sec:exp-form}, before detailing the core ideas of our proof strategy in Section \ref{sec:strategy}.

{\bf Notations.}
The $L^2$ inner product is defined as
\begin{equation}\label{eq:inner-prod}
\langle f,g\rangle_{L^2}=\int_{-\pi N}^{\pi N} f(x)\overline{g(x)}dx,
\end{equation}
and the Fourier and inverse Fourier transforms are given by
\begin{equation}\label{eq:Fourier-conventions}
\widehat f(k)=\int_{-\pi N}^{\pi N} f(x)\frac{e^{-ikx/N}}{\sqrt{2\pi N}}dx \quad\text{and}\quad f(x) = \sum_{k \in \mathbb{Z}} \widehat{f}(k) \frac{e^{ikx/N}}{\sqrt{2\pi N}}.
\end{equation}
Throughout, the error norm is $L^2$: we denote by $\|\cdot\|$ either the $L^2$-norm of a function or the operator norm on $L^2$ (or $L^2_+$).
We note that the choice of convention of the Fourier transforms and the scaling in the initial condition \eqref{eq:id} is the same as in the work of Vassilev \cite{V-25}.

\begin{rem}[$H^s$-norm of the initial data]
We note that by our definition \eqref{eq:id} of the initial data we have $\mathbb{E} |u_0(x)|^2 \lesssim 1$ for all $x\in\mathbb{T}_N$, while $\| u_0\|_{H^s} \lesssim \sqrt{N}$ for $s\ge 0$.
\end{rem}

\subsection{Statements of the main results}\label{sec:main-res}

Our main theorem is presented next, and allows for $L^2$-error bounds between the solution and its linearization {\it up to the kinetic timescale} $T_{kin} = \epsilon^{-2}$, with a logarithmic loss.

\begin{theorem}\label{thm:main}
Consider the solution $u(t)$ to \eqref{eq:BO}  with random initial data \eqref{eq:id}. Denote by $u_{\rm lin}(t) = e^{t\partial_x |D|}u_0$ the linear flow. There exists a constant $C>0$ such that for all $N\ge 3$ and $\epsilon\le 1$ the estimate
\[
\mathbb{E} \|u(t) - u_{\rm lin}(t) \|_{L^2}^2 \le C \, t \epsilon^2 \log (N/\epsilon)^6 \, \mathbb{E} \| u_0\|_{L^2}^2
\]
holds for all times $t\ge 0$.
\end{theorem}
We emphasize that the above bound is small for $t \le \epsilon^{-2}(4/C)\log(N/\epsilon)^{-6}$, for larger times the estimate is trivial using the preservation of the $L^2$ norm of the solutions.

We highlight that the analysis presented above holds independently of any specific scaling law between $N$ and $\epsilon$. If we enter the kinetic regime and consider $\epsilon = N^{-\gamma}$ with $\gamma \in (0,1]$, then our results hold uniformly over this entire range of $\gamma$.
This is in accordance with the physical arguments of Nazarenko \cite{Naz11}.

The above result is stated in expectation, we can also write it as a high probability event: for all $N\ge 3$, $t\ge 0$ and $\epsilon \le 1$,
\[
\|u(t) - u_{\rm lin}(t) \|_{L^2}^2 \le C \, t \epsilon^2 \log (N/\epsilon)^6 \| u_0\|_{L^2}^2
\] 
holds with probability $1-(\frac{N}{\epsilon})^{-c\log(N/\epsilon)}$, where $c>0$ is an absolute constant. Note that the probability of this event converges to one super-polynomially in $N/\epsilon$.

By adapting the same proof strategy as that of Theorem \ref{thm:main}, we obtain the following error bound on the spectrum $\mathbb{E}|\widehat{u}(t,k)|^2$, in average over $k$.

\begin{theorem}\label{thm:moment}
Consider the solution $u(t)$ to \eqref{eq:BO} with random initial data \eqref{eq:id}. There exists a constant $C>0$, such that for all $N\ge 3$, $\epsilon\le 1$ and $t\ge0$,
\[
\frac{1}{N} \sum_{k\in\mathbb{Z}}\left| \mathbb{E} |\widehat{u}(t,k)|^2 - \mathbb{E} |\widehat{u}(0,k)|^2 \right| \le C \, t \epsilon^2 \log (N/\epsilon)^6.
\]
\end{theorem}

{\bf A detailed comparison with prior one-dimensional works in the literature.}
We start by comparing our results with existing one-dimensional studies in the {\it kinetic regime} $\gamma \in (0,1]$, which brings us to the unique work of Vassilev \cite{V-25}. As previously mentioned, Vassilev establishes rigorous bounds on the spectrum for the MMT equation up to timescales $T \sim T_{\rm kin}^{5/8}$ (which can be improved to $T_{\rm kin}^{2/3}$), but cannot go up to the kinetic time $T_{\rm kin}$ due to combinatorial obstructions, see also \cite{DIP25b, VW-26}. In particular, the MMT equation is governed by a parameter $\sigma$ dictating the dispersion relation;  for $1 < \sigma \le 2$ (where $\sigma=2$ corresponds to the 1D cubic NLS equation), the associated collision integral is trivial.
For these subcritical times, she rigorously shows that  
 the error $ |\, \mathbb{E}|\widehat{u}(t,k)|^2 - \mathbb{E}|\widehat{u}(0,k)|^2 \,|$  is bounded, uniformly in $k$, by $o(t/T_{\rm kin})$. This implies trivial dynamics, meaning no kinetic description emerges, up to $T_{\rm kin}$, since any nontrivial kinetic contribution would manifest as an $O(t/T_{\rm kin})$ term in the expansion over the times $t\le T_{\rm kin}^{5/8}$ where the bounds apply. This work provides the first rigorous validation that no kinetic description appears up to $T_{\rm kin}$, leaving the interesting question of what happens after these times. Conversely, for $0 < \sigma < 1$, where the collision integral is nontrivial, the associated WKE is rigorously derived up to these subcritical times.
In comparison, Theorem \ref{thm:moment} establishes an error bound of order $O(t/T_{\rm kin})$ between the spectrum at time $t$ and time zero, on average over $k$, all the way up to the full kinetic timescale $T_{\rm kin}$, with logarithmic factors. 
In an upcoming paper, we will detail what happens when we push our method one order higher to achieve an $o(t/T_{\rm kin})$ error bound for all $t<T_{\rm kin}$.

Furthermore, while many prior works rely on restricted scaling laws (e.g., holding only for specific values of $\gamma$) to manage the intricate counting estimates required to bound Feynman diagrams (see, for example, \cite[Theorem~1.2]{V-25}), our approach bypasses these techniques entirely, which can explain why we are not in need of such a condition. For a discussion of results in higher-dimensional settings, we refer the reader to Section~\ref{eq:WKliterature}.

Finally, the case $\gamma > 1$ corresponds to dynamics outside the kinetic regime, falling instead into the framework of \emph{discrete wave turbulence}. In this setting, the long-time dynamics for the Benjamin-Bona-Mahony equation has been extensively studied by de Suzzoni~\cite{deSuzzoniBBM2023} and for the 1D NLS equation by Jin--Ma~\cite{JinMa2021}.

Before we say more about our proof strategy, we need to introduce the explicit formula for the solution $u$ to the \eqref{eq:BO} equation, which 
is done below.

\subsection{Explicit formula}\label{sec:exp-form}

In this section, we introduce the explicit formula found by Gérard \cite{G-23}, which serves as the vital starting point in our analysis.

Crucial for the analysis is the space in which we study the operators involved in the explicit formula. We define the Hardy space of $L^2$ functions with nonnegative Fourier modes,
\begin{equation}
\label{eq:Hardy}
L^2_{+} = \{f\in L^2(\mathbb{T}_{N}) : \widehat{f}(k) = 0 \ \text{for} \ k<0 \},
\end{equation}
and, for $s\ge0$, $H^s_{+} = L^2_{+} \cap H^s$, where $H^s$ denote the classical Sobolev spaces.

We  also define the Riesz--Szeg\H o projector $\Pi$, which is the orthogonal projector from $L^2$ to~$L^2_{+}$ given in Fourier space by
\begin{equation}
\label{eq:Pi}\tag{$\Pi$}
\widehat{\Pi f}(k) = \mathbbm{1}_{k\ge 0} \, \widehat{f}(k), \quad f\in L^2(\mathbb{T}_N).
\end{equation}

\renewcommand*{\theHequation}{notag3.\theequation}%
Next, we define two essential operators needed to define the explicit formula for \eqref{eq:BO}. First, the shift operator
$S^*:L^2_+ \rightarrow L^2_{+}$,
 removes the zero-th Fourier coefficient and shifts all positive frequencies by one
\[
S^*f = \Pi(e^{-ix/N}f), \quad\text{i.e.}\quad \widehat{S^*f}(k)=\mathbbm{1}_{k\geq 0}\,\widehat{f}(k+1),\quad f \in L^2_{+}.
\]
Second, given $w\in L^2$, the Lax operator $L_{w}$ is the operator defined on $H^1_{+}$ by
\begin{equation}\label{eq:Lax}
 L_{w}f = Df - T_{w} f, \, \quad T_{w}f = \Pi(wf)
\end{equation}
We note that for fixed $w$ the Lax operator $L_{w}$ is linear on $L^2_{+}$, self-adjoint and bounded from below.

Throughout this paper, rather than utilizing the formulation \cite[Theorem 4]{G-23} as a holomorphic function on the unit disc, we write the formula directly in Fourier variables, see Remark \ref{rem:formula-holomorphic} and Proposition \ref{prop:pf-formula}. By incorporating the scaling parameters $\epsilon$ and $N$
into this Fourier representation, we obtain the following characterization of the solution's Fourier coefficients. Letting $k \in \mathbb{N}$ and  $e_k = \frac{e^{ikx/N}}{\sqrt{2\pi N}}$ denote the $L^2$-normalized Fourier modes, we have
  \begin{equation}
 \begin{aligned}\label{eq:explicitForm}
\widehat{u}(t,k) 
= \left\langle e^{ik\frac{t}{N^2}}\left( e^{2i\frac{t}{N}L_{\epsilon u_0}}S^{*}\right)^k \Pi u_0, e_0 \right\rangle
\end{aligned}
\end{equation}
where in the case $k<0$ we simply have $\widehat{u}(t,k) = \overline{\widehat{u}(t,-k)}$, since $u$ is real-valued. Moreover, by replacing $L_{\epsilon u_0}$ by $D$ we obtain the $k$-th Fourier mode of the linear flow $u_{\rm lin}(t) = e^{t\partial_x |D|}u_0$:
\begin{equation}\label{eq:formula-lin}
\widehat{u}_{\rm lin}(t, k) = \left\langle e^{ik\frac{t}{N^2}}\left( e^{2i\frac{t}{N}D}S^{*}\right)^k \Pi u_0, e_0 \right\rangle.
\end{equation}

The advantage of considering the explicit formula (with $\epsilon=1$ and $N=1$) in Fourier variables, rather than as a holomorphic function on the disc, has been highlighted in recent works \cite{ABCD-26, AL26} for approximating the long-time dynamics of \eqref{eq:BO}.
In particular, \cite{ABCD-26} constructs a discrete version of this Fourier formulation \eqref{eq:explicitForm} yielding a highly accurate numerical scheme with rigorous long-time guarantees and, surprisingly, a computational cost independent of the final time. This was subsequently generalized by \cite{AL26} to allow for low-regularity and structure-preserving  approximations. The explicit formula~\eqref{eq:explicitForm} is also useful for solving other nonlinear dispersive equations which are not known to possess an explicit formula, nor even to be integrable, see \cite{ABCM26}. Furthermore, on the continuous level, the work \cite{Maehlen2026}  exploits the explicit formula on the circle to enable the rigorous understanding of the zero-dispersion limit for \eqref{eq:BO}.
Our work also leverages this Fourier representation of the solution, while redirecting its application to wave turbulence theory.

Following the proof of Gérard \cite{G-23} in the holomorphic setting, we provide a succinct derivation of the characterization \eqref{eq:explicitForm}, proceeding directly from the Lax property. We hope this allows the reader to gain a better understanding of how this formula comes together.

\begin{proposition}\label{prop:pf-formula}
Given $u_0\in H^2(\mathbb{T}_N)$, the unique solution $u$ of \eqref{eq:BO} satisfies \eqref{eq:explicitForm}.
\end{proposition}
To prove this we need two lemmas which follow from the computations in \cite[Proof of Theorem 4]{G-23}. Given $L_{u'}$ the Lax operator defined in \eqref{eq:Lax} with $\epsilon=1$ and $N=1$, we define on $L^2_{+}(\mathbb{T})$ the second Lax operator by 
$$B_{u'} = i(T_{|D|u'} - T^2_{u'}) + iL^2_{u'}.$$  
\begin{lemma}
\label{lax-prop}
Let $u'(t')$ be the solution of \eqref{eq:BO} in the case $\epsilon=1$ and $N=1$ and with initial data $u_0' \in H^2(\mathbb{T})$. Denote by $\mathcal{U}(t')$ the operator-valued solution of the linear ODE
\[
\frac{d}{dt'}\mathcal{U}(t')=B_{u'(t')} \mathcal{U}(t'), \quad \mathcal{U}(0)=I.
\]
Then  for every $t' \in \mathbb{R}$, $\mathcal{U}(t')$ is unitary on $L_{+}^2$, and
\begin{equation}\label{eq:lax-prop}
L_{u'(t')}=\mathcal{U}(t') L_{u_0'} \mathcal{U}(t')^*,
\end{equation}
where $ \mathcal{U}(t')^* = \mathcal{U}(t)^{-1}$ is the adjoint of $\mathcal{U}(t')$.

\end{lemma}
The unitarity of $\mathcal{U}$ comes from the skew-adjointness of $B$, and equation \eqref{eq:lax-prop} from the Lax property $\frac{dL}{dt} = [B,L]$.
\begin{lemma} Under the conditions of Lemma \ref{lax-prop} we have
\begin{align*}
&\mathcal{U}(t')^{*} 1 =1 \\
&\mathcal{U}(t')^{*} \Pi u'(t') = \Pi u_0'\\
&\mathcal{U}(t')^*S^*\mathcal{U}(t') = e^{it'}e^{2it'L_{u_0'}}S^{*}.
\end{align*}
\end{lemma}
For the interested reader, we note that to obtain the first and third identities in the above lemma, one needs to evaluate each identity at $t'=0$, and to compute its time-derivative. The second equality follows directly from the first, combined with \eqref{eq:lax-prop}, by observing that $L_{u'} 1 = -\Pi u'$. The third is the most subtle, requiring the computation of the commutator $[S^*,B] = i(I +2L_{u'})S^*$ and uses \eqref{eq:lax-prop} once again.
\begin{proof}[Proof of Proposition \ref{prop:pf-formula}]
Let $u_0' \in H^2(\mathbb{T})$ and $u'(t')$ be the corresponding solution to \eqref{eq:BO} with $\epsilon = 1$ and $N=1$. We will first show the derivation of the explicit formula in this unscaled setting.

It follows from the above lemma that
\begin{equation}
\begin{aligned}\label{eq:derivation}
\langle (e^{it'}e^{2it'L_{u_0'}}S^{*})^k\Pi u_0',1\rangle  &= \langle (\mathcal{U}(t')^* S^* \mathcal{U}(t'))^k \mathcal{U}^* \Pi u'(t'), \mathcal{U}(t')^* 1 \rangle \\
& = \langle (S^{*})^k \Pi u'(t'),1 \rangle\\
& = \sqrt{2\pi}\, \widehat{u'}(t',k)
\end{aligned}
\end{equation}
since $\langle \Pi u'(t'), S^k 1 \rangle = \langle \Pi u'(t'), e^{ikx} \rangle$. This allows us to recover Gérard's explicit formula on the torus $\mathbb{T}$. We now rescale the solution, following our choice of inner-product \eqref{eq:inner-prod} and Fourier transforms \eqref{eq:Fourier-conventions}, to obtain the formula for \eqref{eq:BO}.
We let
\[
u'(t', x') = N \epsilon u(t, x), \quad \text{with} \quad t= N^2 t', \quad x = N x',
\]
and $f'(x') = f(x)$ for $f\in L^2(\mathbb{T}_N)$.
We then have
$D' f'(x') = ND f(x)$, $T_{u_0'} f'(x')= NT_{\epsilon u_0} f (x)$ and hence \[L_{u_{0}'} f'(x')= N L_{\epsilon u_0}f(x).\]
Plugging this into \eqref{eq:derivation} yields the desired formula \eqref{eq:explicitForm}. 
\end{proof}

\begin{rem}\label{rem:formula-holomorphic}
Given $u'$ solution to \eqref{eq:BO} with $\epsilon = 1$ and $N=1$, the explicit formula on the torus \cite[Theorem 4]{G-23} is given by
\begin{equation}
\label{eq:explicit-BO-disc}
\Pi u'(t', z)=\left\langle\left(I-z e^{i t'} e^{2 i t' L_{u_0'}} S^*\right)^{-1} \Pi u_0', \frac{1}{\sqrt{2\pi}}\right\rangle, \quad \forall z  \in \mathbb{C}, \quad |z| <1.
\end{equation}

Nevertheless, for our asymptotic expansion, the Fourier variable formulation \eqref{eq:explicitForm} is the most suitable; see also \cite[Remark 5]{G-23}.
\end{rem}

\subsection{Strategy of proof and outline}\label{sec:strategy}

Our approach significantly differs from prior works in wave kinetic theory that rely on tree series expansions via Duhamel iterates of the underlying PDE, see Remark~\ref{rem:no-diagrams} below. Instead, we directly iterate the rescaled explicit
formula, which compactly encodes the integrable structure of the equation.

\paragraph{A discrete Dyson series.}
We recall that $e_k = \frac{e^{ikx/N}}{\sqrt{2\pi N}}$ and let $t_N=\frac{2t}{N}$. The rescaled explicit formula for the nonlinear and linearized solution are given in \eqref{eq:explicitForm} and \eqref{eq:formula-lin} respectively.
Iterating the Duhamel expansion for $e^{it_N L_{\epsilon u_0}}$ along the diagonal flow $e^{it_N D}$ gives
\begin{equation}\label{eq:lax-duh}
e^{it_N L_{\epsilon u_0}} - e^{it_N D} = \mathcal{I}_1 + \mathcal{I}_2 + \ldots
\end{equation}
with
\begin{equation}
\begin{aligned}
&\mathcal{I}_1 = \int_0^{t_N} e^{i(t_N - s)D} (-i \epsilon T_{ u_0}) e^{is D} \, ds, \qquad \text{and} \\
& \mathcal{I}_2 = \int_0^{t_N} \int_0^s e^{i(t_N - s)D} (-i \epsilon T_{ u_0}) e^{i(s - r)D} (-i \epsilon T_{ u_0}) e^{ir D} \, dr \, ds. 
\end{aligned}
\end{equation}
This yields the discrete Dyson series for the operators appearing inside the explicit formula
\begin{equation}\label{eq:dyson-sp}
(e^{it_{N} L_{\epsilon u_0}}S^*)^k - (e^{it_{N}D}S^*)^k = \sum_{j\ge 1} \mathcal{T}_j(k), 
\end{equation}
where $\mathcal{T}_j(k)$ are linear operators on $L^2_+$ containing exactly $j$ factors of the Toeplitz operator $\epsilon T_{u_0}$. For instance, 
\[\mathcal{T}_1(k) = \sum_{j'=1}^k (e^{it_ND} S^*)^{k-j'} \mathcal{I}_1S^* (e^{it_ND} S^*)^{j'-1}.
\] Here $k$ denotes the $k$-th Fourier mode, acting as a discrete time variable. Combining this with the formulas \eqref{eq:explicitForm} and \eqref{eq:formula-lin} gives 
\[
\widehat{u}(t,k) = e^{itk/N^2} \sum_{j\ge 0} \langle \mathcal{T}_j(k) \Pi u_0, e_0 \rangle
\]
and the $L^2$ bound
\begin{equation}
\| u(t) - u_{\rm lin}(t)\|^2 \le 2\sum_{k\ge 0} |\sum_{j\ge 1} \langle \mathcal{T}_j(k) \Pi u_0, e_0\rangle|^2.
\end{equation}
The primary advantage of \eqref{eq:dyson-sp} over standard Duhamel expansions of the underlying equation is that it recasts
the nonlinear dynamics as a composition of \textit{linear} operators on $L^2_+$.

\paragraph{Commuting out the shifts: a continuous Dyson series independent of $k$.}
Obtaining bounds on $\| \mathcal{T}_j(k)\|$ for fixed $k$ is not sufficient to conclude the argument as it leads to a loss of a factor of $N$:
bounding each coefficient
$\langle \mathcal{T}_j(k)\Pi u_0,e_0\rangle$ by its norm $\|\mathcal{T}_j(k)\|\,\|\Pi u_0\|_{L^2}$ and summing in $\ell^2$ over the
$O(jN)$ modes $k$, loses a factor $N$. The sum over $k$ coming from the $\ell^2$ norm has to be carried out
before any operator norm is taken. To this end we obtain a new formula for the $j$-th order term, denoted by $\tilde{\mathcal{T}}_j$, which does not depend on $k$. The derivation is enabled by exploiting the  commutation relations between the shift $S^*$, the transport $e^{it_ND}$ and the
Toeplitz operator $T_{u_0}$ (Section~\ref{sec:tilde-T-j}; see Lemma~\ref{lem:comm} and Propositions~\ref{prop:T_j-formula}--\ref{prop:tilde-T_j}), which give
\begin{equation}\label{eq:strategy-tilde}
\begin{gathered}
\langle \mathcal{T}_j(k)\Pi u_0,e_0\rangle = \omega^{k(k-1)/2}\,\langle \tilde{\mathcal{T}}_j\,\Pi u_0,e_k\rangle,
\\[.2em]
\tilde{\mathcal{T}}_j = (-i\epsilon)^j\int_{0<s_1<\cdots<s_j<2t(j+1)} V_N(s_j)\cdots V_N(s_1)\,ds_1\dots ds_j,
\end{gathered}
\end{equation}
where $|\omega|=1$ and
\begin{equation}\label{eq:strategy-VN}
V_N(s)=\Pi_{\ge s/t_N}\,(e^{-isD}u_0)\,\Pi_{\ge s/t_N}.
\end{equation}
Above, $\Pi_{\geq \tau}$ is used for the Fourier projection to frequencies $k \geq \lceil \tau\rceil$, and $(e^{-isD}u_0)$ is 
to be read as a multiplication operator.  
The sum over $k$ is then absorbed, and it remains to bound $\| \tilde{\mathcal T}_j\|$ in $L^2$ norm (Section~\ref{sec:pf-thm}):
\begin{equation}\label{eq:strategy-parseval}
\|u(t)-u_{\rm lin}(t)\|^2\le 2 \sum_{j,j'\ge 1}\sum_{k\ge 0} \langle 
\tilde{\mathcal{T}}_j \Pi u_0, e_k\rangle \langle 
e_k, \tilde{\mathcal{T}}_{j'} \Pi u_0 \rangle
\le 2\,\Big(\sum_{j\ge 1}\|\tilde{\mathcal{T}}_j\|\Big)^2\,\|u_0\|^2.
\end{equation}
The problem is thus reduced to bounding in operator norm the terms $\tilde{\mathcal{T}}_j$ of a continuous Dyson series, consisting in integrals of the random operators $V_N(s)$ over a domain which grows with~$j$.
We emphasize that $V_N(s)$ are not multiplication operators,  they are non-local operators.
Indeed, the explicit formula does not involve the propagator $e^{it_NL_{\epsilon u_0}}$ alone, but its composition with the shift
$S^*$, repeated $k$ times. Commuting the shifts through the Toeplitz operators turns them into the moving frequency
cut-offs $\Pi_{\ge s/t_N}$, which remove one more Fourier mode every $t_N$ units of time. For this reason, obtaining the probabilistic bounds for the first order term $\tilde{\mathcal{T}}_1$  requires matrix concentration inequalities, as further discussed in what follows.

\paragraph{Square-root improvement for the first-order term.}
The key estimate proved in Section~\ref{sec:base-case} (Proposition~\ref{prop:T_1}) is that, with high probability, for any $[a,b] \subset [0, 4t]$ with $t\le \epsilon^{-2}$
\[
\|\tilde{\mathcal{T}}_1(a,b)\|\lesssim \epsilon\sqrt{b-a}\,\sqrt{\log N} \qquad \text{where}
\qquad \tilde{\mathcal{T}}_1(a,b)=-i\epsilon\int_a^b V_N(s)\,ds.
\]
The proof requires splitting
into low ($\tilde{\mathcal{T}}_1\Pi_{\le 3N}$) and high ($\tilde{\mathcal{T}}_1\Pi_{\ge 3N}$) frequencies.
On high frequencies the analysis is simpler as the projections $\Pi_{\ge s/t_N}$ in $V_N(s)$ can be removed: $\tilde{\mathcal{T}}_1(a,b)$ becomes the
multiplication by $-i\epsilon\int_a^b e^{-isD}u_0\,ds$, a Gaussian trigonometric polynomial whose $L^\infty$-norm is controlled by a
union bound on a grid; the correct scaling $\epsilon\sqrt{b-a}$ comes from the oscillatory integrals $\int_a^b e^{-is\ell/N}ds$
(Proposition~\ref{prop:high-T_1}). On lower frequencies, however, the $\Pi_{\ge s/t_N}$ remain and $\tilde{\mathcal{T}}_1(a,b)$ is non-local.
Nevertheless, it is of finite rank $O(N)$, allowing us to leverage matrix concentration inequalities. In particular, the first-order term $\tilde{\mathcal{T}}_1 \Pi_{\le 3N}$ is linear in the Gaussian randomness $\eta_n$, making it a \textit{structured random matrix} schematically of the form
\[
\tilde{\mathcal{T}}_1 \Pi_{\le 3N} = \sum \eta_n B_n
\]
for deterministic operators $B_n$. Following \cite{BDH-25}, we apply the non-commutative Khintchine inequality of Pisier--Lust-Piquard~\cite{PLP-91} to obtain an operator norm concentration inequality for $\|\tilde{\mathcal{T}}_1 \Pi_{\le 3N}\|^2$ in terms of the deterministic operator $\|\sum_n B_n^*B_n\|$ (Theorem~\ref{thm:nck}).
On the deterministic level, evaluating the oscillatory time integral explicitly yields an upper bound on $\sum_n \|B_n\|^2$ proportional to $(b-a)\epsilon^2$. Crucially, this captures a square-root improvement over the naive triangle inequality bound, scaling as $(b-a)\epsilon^2$ rather than $((b-a)\epsilon)^2$ thanks to the mixed-term cancelation and to the gain coming from the integration of the oscillatory integral (Proposition~\ref{prop:low-T1}).

\paragraph{Higher-order terms.}
In Section~\ref{sec:higher-T-j}, the terms $\tilde{\mathcal{T}}_{j}$, $j\ge 2$, are controlled on a single event of high probability $\Omega$ for which the first-order bound
holds on all dyadic subintervals of~$[0,4t]$ (Definition~\ref{def:omega}, Proposition~\ref{prop:omega-prob}, and Remark~\ref{rem:T-1-small-interval}). A central ingredient is the product rule (Lemma~\ref{lem:product_rule})
\[
\tilde{\mathcal{T}}_j(a,b)=\sum_{j'=0}^{j}\tilde{\mathcal{T}}_{j'}(m,b)\,\tilde{\mathcal{T}}_{j-j'}(a,m), \qquad a\le m\le b,
\]
which iterated along dyadic subdivisions, propagates the square-root improvement coming from the bound of $\tilde{\mathcal{T}}_1$ to higher orders on these intervals
(Lemma~\ref{lem:T2_bound} and Proposition~\ref{prop:Tj_bound}). However, an additional subtlety arises as the time interval $[0,2t(j+1)]$ of
$\tilde{\mathcal{T}}_j$ grows with $j$, and a union bound over all $j\ge 1$ is required.
To remedy this, we observe that the commutation relations imply
\[
V_N(s+t_N) = (e^{it_ND}S^*)^*\,V_N(s)\,(e^{it_ND}S^*).
\]
Consequently, we show that the norm of
$\tilde{\mathcal{T}}_j(a,b)$ is invariant under translations of $[a,b]$ by multiples of $t_N$
(Lemmas~\ref{lem:covariance} and~\ref{lem:comm}). Splitting $[0,2t(j+1)]$ into $j+1$ translates of $[0,2t]$ then gives, up to logarithmic
factors, $\|\tilde{\mathcal{T}}_j\|\le (C\epsilon\sqrt{t}\,)^j$ for all $j\ge 1$ simultaneously
(Proposition~\ref{prop:Tj_uniform}), and the series in \eqref{eq:strategy-parseval} is geometric as long as
$t\lesssim \epsilon^{-2}$, up to logarithmic factors, concluding the proof of Theorem~\ref{thm:main} (Section~\ref{sec:pf-thm}). The proof of Theorem~\ref{thm:moment}, given right after that of Theorem~\ref{thm:main} in Section \ref{sec:pf-thm}, uses the same arguments together with the cancellation in expectation of the  term of order $\epsilon$ in the cross term, which follows from the i.i.d. randomness of the initial data.

\paragraph{Comparison with \cite{BDH-25}.}
The idea of deducing the square-root gain $\epsilon\sqrt{t}$ for all the terms of a Dyson series from that of the first
one, and of bounding the first one with the non-commutative Khintchine inequality, is due to \cite{BDH-25}. There the second author and collaborators   study the linear Schr\"odinger equation
$i\partial_t\psi=(H_0+\lambda V)\psi$ on $\mathbb{Z}^d$ and $\mathbb{R}^d$, $d\ge 2$, with a random potential $V$, which
they treat as a perturbation of the free flow to obtain tail bounds for $e^{-it(H_0+\lambda V)}-e^{-itH_0}$. In their
framework the building block of the Dyson series is the random operator $e^{isH_0}Ve^{-isH_0}$.

The central difference in our setting is that our equation is nonlinear and set on the one-dimensional torus $\mathbb{T}_N$. Through
the explicit formula~\eqref{eq:explicitForm}, the role of time is played by the Fourier mode $k$, and the
perturbation is the Toeplitz term $\epsilon T_{ u_0}$ of the Lax operator $L_{\epsilon u_0}=D-\epsilon T_{ u_0}$. Together
with the shift $S^*$, applied $k$ times, and the scaling in $N$, this produces the random non-local operators \eqref{eq:strategy-VN}:
\[
V_N(s) = \Pi_{\ge s/t_N}\,(e^{-isD}u_0)\,\Pi_{\ge s/t_N} = \Pi_{\ge s/t_N}\,e^{-isD}T_{u_0}e^{isD}\,\Pi_{\ge s/t_N} ,
\]
 which is of different nature due to the frequency cut-offs coming from the shift operators. Moreover, the time intervals $[0,2t(j+1)]$ grow with $j$, whereas in~\cite{BDH-25} all
the terms live on $[0,t]$. This requires an invariance under time translations, Lemma~\ref{lem:covariance}, which is
closer in spirit to the time-periodic potentials of~\cite[Section 5]{BDH-25}.

Finally, in~\cite{BDH-25} the variance $\sum_n B_n^*B_n$ entering the Khintchine inequality is bounded by
means of the pointwise dispersive decay $|t|^{-d/2}$ of the free Schr\"odinger propagator. No dispersive estimate is
needed here, and none is available since the free transport flow $e^{-isD}$ is not dispersive. Instead, using the explicit formula, the time integration of the oscillatory integrals can be carried out to bound $ \sum_n \| B_n\|^2$
explicitly.

\begin{rem}[A proof without tree expansions]\label{rem:no-diagrams}
Our proof avoids diagrammatic arguments altogether, in the spirit of \cite{BDH-25}, thanks to three ingredients. The first, which makes the mechanism we adopt  possible, is the
formula for $\tilde{\mathcal{T}}_j$ \eqref{eq:strategy-tilde}: it expresses the solution of the fully nonlinear problem through the evolution of
random \emph{linear} and nonlocal operators. The second is an estimate
in operator norm for the first term $\tilde{\mathcal{T}}_1$ of the Dyson series. This is where the randomness plays
its role: the cancellations are obtained from a sup-norm bound at high frequencies and from the non-commutative Khintchine (NCK)
inequality at lower frequencies. Although we use 
NCK as a black box, it is instructive to note that its proof
involves estimating high-order moments of the operator.  However, instead of using a full
diagrammatic expansion to bound these moments, it uses matrix inequalities to
reduce the diagrams only to the ``ladder case'', which can be easily estimated.
The final step required to remove any diagrammatic argument in our proof is to deduce bounds on the
higher order terms of the Dyson series expansion in terms of the first one.  This is possible
because of an almost-product structure (Lemma~\ref{lem:product_rule}) for the terms in the Dyson series, and its invariance under shifts by $t_N$ (Lemma~\ref{lem:covariance}) along with the fact
that the operator norm is
itself submultiplicative: no expectation of a higher-order term is ever computed.
\end{rem}

\section{Proof of the main results}
\subsection{Constructing the perturbative expansion}\label{sec:tilde-T-j}
We start by proving the commutation identities required for the derivation of the perturbative expansion of $(e^{it_{N} L_{\epsilon u_0}}S^*)^k$ in terms of $\tilde{\mcal{T}}_j(k)$ as in~\eqref{eq:strategy-tilde}.   We will use the operator $V_N$ defined in~\eqref{eq:strategy-VN} which we recall below,
\begin{equation}
\label{eq:VNdef}
    V_N(s) := \Pi_{\geq s/t_N} (e^{-isD}u_0) \Pi_{\geq s/t_N}, \quad  t_N=\frac{2t}{N}.
\end{equation}
\begin{lemma}\label{lem:comm}
Let $U=e^{it_N D}$ and $V_N(s)$ as in~\eqref{eq:VNdef}, we have for all $s\ge 0$
\begin{equation}\label{eq:comm-1}
T_{e^{-isD}u_0}S^* = S^*(e^{-isD} u_0) \Pi_{\ge 1}
\end{equation}
and 
\begin{equation} \label{eq:comm-2}
V_N(s)US^* = US^*V_N(s+t_N).
\end{equation}
\end{lemma}
\begin{proof}
The first commutation identity follows from the fact that for $v\in L^{\infty}$ and $f\in L^2_{+}$, we have $T_vS^{*}f = S^{*}(v \Pi_{\ge 1} f)$, which can be verified by mapping in Fourier space. We obtain the desired result by taking $v = e^{-isD}u_0$.

Next, by mapping in Fourier space we have the following identities: 
\[
\Pi_{\ge \ell}S^{*} = S^{*}\Pi_{\ge \ell +1},\quad \Pi_{\ge \ell}U = U\Pi_{\ge \ell}, \quad \text{and}\quad (e^{-isD}u_0)U = U(e^{-i(s+t_N)D}u_0).
\]
 Thus, the second identity is obtained by successively applying these commutations: given $f\in L^2_{+}$ we have
\begin{align*}
V_N(s)US^{*}f &= \Pi_{\ge \frac{s}{t_N}}(e^{-isD}u_0)\Pi_{\ge \frac{s}{t_N}}US^*f\\
&= U \Pi_{\ge \frac{s}{t_N}}(e^{-i(s+t_N)D}u_0)\Pi_{\ge \frac{s}{t_N}}S^*f \\
&= US^{*} \Pi_{\ge 1+ \frac{s}{t_N}} (e^{-i(s+t_N)D}u_0) \Pi_{\ge 1+\frac{s}{t_N}}f\\
&= US^{*} V_N(s+t_N)f
\end{align*}
which concludes the proof.
\end{proof}
With these commutation relations we can now derive a clean expression for $\mathcal{T}_j(k)$.
\begin{proposition}\label{prop:T_j-formula}
Fix $k\ge 1$, let $U=e^{it_N D}$, $\mathcal{T}_{0}(k) = (US^*)^k$ and define $\mathcal{T}_{j}(k)$ to be the term of order $\epsilon^j$  in the Dyson series' expansion:
$
\left(e^{it_NL_{\epsilon u_0}}S^{*}\right)^k  = \sum_{j\ge0} \mathcal{T}_{j}(k).
$
We have an integral formula for $\mathcal{T}_j(k)$ given by
\begin{equation}\label{eq:formula-T_j}
\mathcal{T}_j(k) = (-i\epsilon)^j (US^{*})^k \int_{0 < s_1 < \cdots < s_j < kt_N} V_N(s_j) \cdots V_N(s_1) ds_1 \dots ds_j.
\end{equation}
\end{proposition}
To simplify the notation for the integrals below, we define the simplex
\[
\triangle_j(t) := \{ (s_1,\cdots, s_j) \mid 0 < s_1 < \cdots < s_j < t\}.
\]
\begin{proof}
We show by induction on $k$ that \eqref{eq:formula-T_j}  holds for all $j\ge 0$. Recall that the Toeplitz operator $T_{w}$ is defined on $L^2_{+}$ by $T_{w}=\Pi(w \ \cdot)$. \smallskip

\noindent {\it Base case, $k=1$.} The case $j=0$ is trivial, hence we consider $j\ge 1$.
Duhamel's formula gives
\[
e^{it_N L_{\epsilon u_0}} = e^{it_N D} + \int_0^{t_N} e^{i(t_N - s)D} (-i\epsilon T_{u_0}) e^{is L_{\epsilon u_0}} \, ds.
\]
Iterating this identity results in the Dyson series
\[
e^{it_N L_{\epsilon u_0}} = e^{it_N D} + \sum_{j\ge 1} \int_{\triangle_j(t_N)} e^{i(t_N - s_j)D} (-i\epsilon T_{u_0}) e^{i(s_j - s_{j-1})D} \cdots (-i\epsilon T_{u_0}) e^{is_1 D} \, ds_1 \dots ds_j.
\]
Multiplying on the right by $S^*$ yields
$
e^{it_N L_{\epsilon u_0}} S^* = \sum_{j\ge 0} \mathcal{T}_j(1),
$
where $\mathcal{T}_0(1) = U S^*$ and, for $j \ge 1$,
\[
\mathcal{T}_j(1) = \int_{\triangle_j(t_N)} e^{i(t_N - s_j)D} (-i\epsilon T_{u_0}) e^{i(s_j - s_{j-1})D} \cdots (-i\epsilon T_{u_0}) e^{is_1 D} S^* \, ds_1 \dots ds_j.
\]
It thus follows from the above expression of $\mathcal{T}_j(1)$
and by applying $j$ times the commutation identity~\eqref{eq:comm-1}, that
\begin{align*}
\mathcal{T}_j(1) 
&= \int_{\triangle_j(t_N)}e^{i(t_N-s_j)D}(-i\epsilon T_{u_0})e^{i(s_j-s_{j-1})D} \dots (-i\epsilon T_{u_0})e^{is_1 D}S^* d\vec{s}\\
& = (-i\epsilon)^j U \int_{\triangle_j(t_N)} T_{e^{-is_jD}u_0}\dots T_{e^{-is_1 D}u_0}S^* d\vec{s}\\
& = (-i\epsilon)^j US^{*} \int_{\triangle_j(t_N)} \Pi_{\ge 1} (e^{-is_j D}u_0)\Pi_{\ge 1} \dots (e^{-is_1 D}u_0)\Pi_{\ge 1} d\vec{s},
\end{align*}
where in the last line we use that $S^{*} = S^{*}\Pi_{\ge 1}$. By noticing that $\Pi_{\ge 1} = \Pi_{\ge s_\ell/t_N}$ since $0<s_\ell/t_N<1$ for $1\le\ell\le j$, this concludes the case $k=1$.
\newline

\noindent {\it Induction argument for $k\ge 2$.} Let $s_{0} = 0$ and $s_{j+1} = kt_N$. First, notice that writing $(e^{it_N L_{\epsilon u_0}}S^*)^k = (e^{it_N L_{\epsilon u_0}}S^*)^{k-1}(e^{it_N L_{\epsilon u_0}}S^*)$ immediately gives the discrete product structure:
\[
\mathcal{T}_j(k) = \sum_{j'=0}^j \mathcal{T}_{j'}(k-1) \mathcal{T}_{j-j'}(1).
\]
Using this and the commutation identity \eqref{eq:comm-2} we have
\begin{align*}
\mathcal{T}_{j}(k) &= \sum_{j'=0}^{j} \mathcal{T}_{j'}(k-1) \mathcal{T}_{j-j'}(1)\\
&= (-i\epsilon)^{j} (US^{*})^{k-1} \sum_{j'=0}^{j} \int_{\triangle_{j'}((k-1)t_N)} V_N(r_{j'}) \dots V_N(r_{1})(US^*)d\vec{r} \\
&\qquad\qquad\qquad\qquad\qquad\qquad \cdot \int_{\triangle_{j-j'}(t_N)} V_N(s_{j-j'})\dots V_N(s_1) d\vec{s}\\
&= (-i\epsilon)^{j} (US^{*})^{k} \sum_{j'=0}^{j} \int_{\triangle_{j'}((k-1)t_N)} V_N(r_{j'}+t_N) \dots V_N(r_{1}+t_N)d\vec{r} \\
&\qquad\qquad\qquad\qquad\qquad\qquad \cdot \int_{\triangle_{j-j'}(t_N)} V_N(s_{j-j'})\dots V_N(s_1) d\vec{s}\\
&= (-i\epsilon)^{j} (US^{*})^{k} \sum_{j'=0}^{j} \int_{0<s_1<\cdots<s_{j-j'}<t_N} \int_{t_N<s_{j-j'+1}<\cdots < s_j < kt_N} \\ &\qquad\qquad\qquad\qquad\qquad V_N(s_{j}) \dots V_N(s_{j-j'+1})V_N(s_{j-j'})\dots V_N(s_1) d\vec{s}\\
&= (-i\epsilon)^{j} (US^{*})^{k} \sum_{j'=0}^{j} \int_{\triangle_j(kt_N)} \mathbbm{1}_{s_{j-j'} < t_N < s_{j-j'+1})} V_N(s_j) \dots V_N(s_{1}) d\vec{s} \\
&= (-i\epsilon)^{j} (US^{*})^{k} \int_{\triangle_j(kt_N)} V_N(s_j) \dots V_N(s_1) d\vec{s},
\end{align*}
where in the last line we used the fact that $\sum_{j'=0}^{j} \mathbbm{1}_{t_N \in (s_{j'}, s_{j'+1})} =1$ a.e. in $\triangle_j(kt_N)$. 
This concludes the proof.
\end{proof}

Next, we find an identity for $\langle \mathcal{T}_j(k) \Pi u_0, e_0 \rangle$ in terms of the operator
$\tilde{\mcal{T}}_j$ which does not  depend on $k$.  This formula relies on the compact Fourier support condition on the initial data $u_0$: $\Pi u_0 = \Pi_{\leq N} u_0$.  Below, we use the shorthand notation $\Pi_M = \Pi_{\leq M}$, $M\ge 0$, to mean the projection
onto frequencies at most $M$.  
\begin{proposition}\label{prop:tilde-T_j}
 Let $e_k = \frac{e^{ikx/N}}{\sqrt{2\pi N}}$ and $\omega = e^{it_N/N} = e^{2it/N^2}$. 
We have
\[
\langle \mathcal{T}_j(k) \Pi u_0, e_0 \rangle = \omega^{k(k-1)/2} \langle \tilde{\mathcal{T}}_j \Pi u_0, e_k \rangle
\]
with
\[
 \tilde{\mathcal{T}}_j = \tilde{\mathcal{T}}_j(0,2t(j+1)) := (-i\epsilon)^j\int_{0 < s_1 < \cdots < s_j < 2t(j+1)} V_N(s_j) \dots V_N(s_1)ds_1 \dots ds_j
\]
and where $V_N(s)$ is defined in \eqref{eq:VNdef}.

\end{proposition}
\begin{proof}
Using the fact that for $\ell \ge 0$, $U^{*}e_{\ell} = e^{-it_N \frac{\ell}{N}}e_{\ell} = \omega^{-\ell} e_\ell$ and $S e_\ell = e_{\ell + 1}$ 
we have $(S U^*)^k e_0 = \omega^{-k(k-1)/2}e_k$. In addition, as $u_0$ is of compact support in Fourier space, $\Pi u_0 = \Pi_{N} u_0$ and the multiplication operator $V_N$ increases at most by $N$ the frequency support: 
\begin{equation}\label{eqV_N-support}
V_N(s) \Pi_{j'N} = \Pi_{(j'+1)N} V(s)\Pi_{j'N}.
\end{equation}
Thus using Proposition \ref{prop:T_j-formula}  it follows that
\begin{align*}
(-i\epsilon)^{-j}\langle \mathcal{T}_j(k) \Pi u_0, e_0 \rangle
&= \Bigl\langle \int_{0 < s_1< \cdots < s_j < kt_N}\Pi_{\ge \frac{s_j}{t_N}} V_N(s_j) \dots V_N(s_1) \Pi u_0, (S U^*)^k e_0 \Bigr\rangle \\
&= \omega^{\frac{k(k-1)}{2}} \Bigl\langle \int_{0 < s_1< \cdots < s_j < kt_N} \Pi_{\ge \frac{s_j}{t_N}}\Pi_{(j+1)N} \\
&\qquad\qquad \cdot V_N(s_j)\Pi_{jN} \dots \Pi_{2N}V_N(s_1) \Pi_N u_0, e_k \Bigr\rangle \\
&= \omega^{\frac{k(k-1)}{2}} \Bigl\langle \int_{0 < s_1< \cdots < s_j} \mathbbm{1}_{k\ge s_j/t_N}\mathbbm{1}_{k\le (j+1)N} \\
&\qquad\qquad \cdot V_N(s_j)\Pi_{jN} \dots \Pi_{2N}V_N(s_1) \Pi_N u_0, e_k \Bigr\rangle \\
&= \omega^{\frac{k(k-1)}{2}} \Bigl\langle \int_{0 < s_1< \cdots < s_j} \mathbbm{1}_{(j+1)N\ge s_j/t_N}\Pi_{\ge \frac{s_j}{t_N}}\Pi_{(j+1)N} \\
&\qquad\qquad \cdot V_N(s_j)\Pi_{jN} \dots \Pi_{2N}V_N(s_1) \Pi_N u_0, e_k \Bigr\rangle \\
&= \omega^{\frac{k(k-1)}{2}} \bigl\langle (-i\epsilon)^{-j} \tilde{\mathcal{T}}_j \Pi u_0, e_k \bigr\rangle,
\end{align*}
with $\tilde {\mathcal{T}}_j = (-i\epsilon)^{j} \int_{0<s_1<\cdots<s_j<2(j+1)t}  V_N(s_j) \dots V_N(s_1)$, which concludes the proof.
\end{proof}
\subsection{Proof of the main theorems}\label{sec:pf-thm}

The proof of the main theorem relies on high-probability bounds on $\tilde{\mathcal{T}}_j$.  We state the bound we use in a simple
form that is easy to use for the purpose of the proof.  Its proof combines the first-order estimates of Section~\ref{sec:base-case} with the multiscale induction of Section~\ref{sec:higher-T-j}, which we present after completing the proof of Theorem~\ref{thm:moment}.
\begin{proposition}\label{prop:T_j-bd}
Let $N\ge 3$, $t \le \epsilon^{-2}$ and $A\ge 1$. With probability at least $1-e^{-cA^2}$, we have for all $j\ge 1$
\[
\| \tilde{\mathcal{T}}_j \| = \| \tilde{\mathcal{T}}_j(0,2t(j+1))\| \le \left( C_* A \epsilon \sqrt{t} \log(N/\epsilon)^2\right)^j ,
\]
where $c, C_*>0$ are absolute constants.
\end{proposition}
\begin{proof}
This is Proposition \ref{prop:Tj_uniform} on the event $\Omega$, whose probability is at least $1-e^{-cA^2}$.
\end{proof}

\begin{proof}[Proof of the main Theorem \ref{thm:main}]
Take $A=\log(N/\epsilon)$ in Proposition \ref{prop:T_j-bd} and let $\Omega$ denote the probabilistic event on which the bound  holds. In particular, 
\[\mathbb{P} (\Omega) \ge 1-e^{-c \log(N/\epsilon)^2} = 1- (\frac{N}{\epsilon})^{-c\log(N/\epsilon)}.
\] 
Pointwise on the event $\Omega$, 
it follows from Propositions \ref{prop:T_j-formula} and \ref{prop:tilde-T_j} and from the formulas \eqref{eq:explicitForm} and \eqref{eq:formula-lin} that 
\begin{equation*}
\begin{aligned}
\| u(t) - u_{\rm lin}(t)\|_{L^2}^2 &\le 2\sum_{k\ge 0}|\left\langle \left(\left(e^{it_NL_{\epsilon u_0}}S^{*}\right)^k - \left(e^{it_ND}S^{*}\right)^k\right) \Pi u_0, e_0\right \rangle |^2 \\
&\le 2 \sum_{j, j' \ge 1} \sum_{k\ge 0} 
\langle \mathcal{T}_j(k)\Pi u_0, e_0 \rangle \langle e_0,  \mathcal{T}_{j'}(k) \Pi u_0\rangle\\
&= 2 \sum_{j, j' \ge 1}  \sum_{k\ge 0} 
\langle \tilde{\mathcal{T}}_j\Pi u_0, e_k \rangle \langle e_k, \tilde{ \mathcal{T}}_{j'} \Pi u_0\rangle \\
& = 2 \sum_{j, j' \ge 1} 
\langle \tilde{\mathcal{T}}_j\Pi u_0, \tilde{ \mathcal{T}}_{j'} \Pi u_0\rangle\\
& \le 2 \biggl(\sum_{j\ge 1}  \| \tilde{\mathcal{T}}_j\|_{L^2 \to L^2}\biggr)^2 \| \Pi u_0\|_{L^2}^2.
\end{aligned}
\end{equation*}
For all $t\le \frac{1}{4}C^{-2}_{*} \epsilon^{-2}\log(N/\epsilon)^{-6}$, we have that the series converges geometrically:
\[
\sum_{j\ge 1}  \| \tilde{\mathcal{T}}_j\|_{L^2 \to L^2} \le \sum_{j\ge 1} \left(C_* \epsilon \sqrt{t} \log(N/\epsilon)^3\right)^{j} 
\le 2C_{*}  \epsilon \sqrt{t} \log(N/\epsilon)^3,
\]
which gives the desired bound when restricted to $\Omega$:
\begin{equation}\label{eq:good-bd}
\mathbb{E}[\| u(t) - u_{\rm lin}(t)\|^2\mathbbm{1}_{\Omega}] 
\le 8C_{*}^2  \epsilon^2 t \log(N/\epsilon)^6 \mathbb{E}\| u_0\|^2.
\end{equation}

Finally, on the complementary event $\Omega^c$ we make a deterministic worst case estimate
\[
\|u(t) - u_{\rm lin}(t) \|^2 \le 4\| u_0\|^2
\] 
using the conservation of the $L^2$-norm. Integrating over $\Omega^c$ and applying the Cauchy-Schwarz inequality along with the Gaussian tail bound and the fact that $\mathbb E\|u_0\|^4\le 2(\mathbb E\|u_0\|^2)^2$ we obtain:
\[
\mathbb{E}[\|u(t)-u_{\rm lin}(t) \|^2 \mathbbm{1}_{\Omega^c}] \le 4 (\mathbb{E}\| u_0\|^4)^{1/2} (\mathbb{P}(\Omega^c))^{1/2}
\le 4\sqrt2\,\mathbb E\|u_0\|^2\,(N/\epsilon)^{-\frac c2\log(N/\epsilon)}\le C'\epsilon^2\,\mathbb E\|u_0\|^2,
\]
for $N\ge 3$,
with $C'$ depending only on $c$.
For $t\ge 1$, this bad-event contribution is dominated by the bound \eqref{eq:good-bd} on $\Omega$. Summing the contributions from $\Omega$ and $\Omega^c$ concludes the proof with $C=16(C^*)^2$. 

We note that when $0< t\le 1$ we have the bound 
\[\| \tilde{\mathcal{T}}_j\| \le \epsilon^{j}\frac{(2t(j+1))^j}{j!} \| u_0\|_{L^\infty}^j \le (2et\epsilon \| u_0\|_{L^\infty})^{j}.
\] 
 Moreover, for all $A\ge 1$ we have $\| u_0\|_{L^\infty} \le AC \sqrt{\log N}$ with probability $1-e^{-cA^2}$ with absolute constants $c,C>0$ (see Section \ref{sec:higher-T-j}). By taking $A = \log(N/\epsilon)t^{-1/2}$ and decomposing into the good event $\Omega$ and bad event $\Omega^c$ as in the above, we obtain that on $\Omega$ the series converges geometrically, and that on $\Omega^c$ the estimate can be bounded by that on $\Omega$, for all $t\in [0,\min(1, \frac{1}{4}(C^*)^{-2} \epsilon^{-2}\log(N/\epsilon)^{-6})]$.
\end{proof}

To finish this section, we prove Theorem \ref{thm:moment}, which follows from the proof of Theorem \ref{thm:main}.
\begin{proof}[Proof of Theorem \ref{thm:moment}]

We have $\tilde{\mathcal{T}}_0 = \Id$ and from Proposition 3,
\[
\widehat{u}(t,k) = e^{it k^2/N^2} \sum_{j\ge 0} \langle \tilde{\mathcal{T}}_j \Pi u_0, e_k\rangle,
\]
since $e^{itk/N^2}\omega^{k(k-1)/2} = e^{it k^2/N^2}$. Thus, we have that
$
 | \widehat{u}(t,k)| 
 = |\sum_{j\ge 0} \langle \tilde{\mathcal{T}}_j\Pi u_0, e_k \rangle |
$
 and 
$
 |\widehat{u}(0,k)|= | \widehat{u}_{\rm lin} (t,k)| = |\langle \Pi u_0, e_k \rangle|.
$
Expanding the square of $\widehat{u}(t,k)$ and taking the expectation yields 
\begin{equation}
\begin{aligned}
\mathbb{E} |\widehat{u}(t,k)|^2 = \mathbb{E} |\widehat{u}(0,k)|^2 + 2 \operatorname{Re} \mathbb{E} \,\widehat{u}(0,k) \langle e_k, \sum_{j \ge 1} \tilde{\mathcal{T}}_j \Pi u_0\rangle
+ \mathbb{E}\Big|\sum_{j \ge 1}\langle  \tilde{\mathcal{T}}_j \Pi u_0, e_k \rangle\Big|^2.
\end{aligned}
\end{equation}
Thus, by summing over $k$, the desired error term is bounded by
\begin{equation}\label{eq:exp-decomp}
\begin{aligned}
 \sum_{k \in \mathbb{Z}} \left|\mathbb{E} |\widehat{u}(t,k)|^2 - \mathbb{E} |\widehat{u}(0,k)|^2 \right|
& \le 2 \sum_{k \in \mathbb{N}}| \operatorname{Re} \mathbb{E} \widehat{u}(0,k) \langle e_k, \sum_{j \ge 1} \tilde{\mathcal{T}}_j \Pi u_0\rangle|\\
 &\qquad+ \mathbb{E}\sum_{k \in \mathbb{Z}} |\sum_{j \ge 1}\langle  \tilde{\mathcal{T}}_j \Pi u_0, e_k \rangle|^2.
 \end{aligned}
\end{equation}
First, notice that the last term is exactly the one we bounded in the proof of the first theorem, and as
$\mathbb{E}\| u_0\|_{L^2}^2 \le \tilde C N$, it is at most $C\tilde{C}\, t \epsilon^2 \log(N/\epsilon)^6 N$.

Next, we treat the first term in the RHS of \eqref{eq:exp-decomp}.
First, notice that in the case $j=1$ the expectation 
$
\mathbb{E} \widehat{u}(0,k) \langle e_k,  \tilde{\mathcal{T}}_1 \Pi u_0\rangle
$ vanishes: $\mathcal{T}_1(k)$ contains one sum over $(\eta_k)_{k}$ (i.e. $\mathcal{T}_1(k)= \sum_{\ell \ge 0} \eta_\ell B_\ell$), so the term forms a product of three mean-zero gaussian random variables. Hence, we have 
\begin{equation*}
\begin{aligned}
\sum_{k\in \mathbb{Z}} |\operatorname{Re} \mathbb{E} \widehat{u}(0,k) \langle e_k, \sum_{j \ge 1} \tilde{\mathcal{T}}_j \Pi u_0\rangle|
= \sum_{k\in \mathbb{Z}} |\operatorname{Re} \mathbb{E} \langle \Pi u_0, e_k \rangle \langle e_k, \sum_{j \ge 2} \tilde{\mathcal{T}}_j \Pi u_0\rangle|
 \le \mathbb{E} \sum_{j \ge 2} \| \tilde{\mathcal{T}}_j \| \| \Pi u_0\|^2,
 \end{aligned}
 \end{equation*}
 where to obtain the last inequality we used the fact that a diagonal operator with diagonal values of modulus one has norm one.
We are thus left to bound the terms in $ \tilde{\mathcal{T}}_j$, $j\ge 2$, by that of $\tilde{\mathcal{T}}_2$. This is done in exactly the same manner as in the proof of the first theorem, first in high probability then in expectation. 
In particular, by Proposition~\ref{prop:T_j-bd}, the expectation over $\Omega$ gives a bound of order $t\epsilon^2 \mathbb{E} \| u_0\|^2$ (with log
losses). On $\Omega^c$, the LHS of \eqref{eq:exp-decomp} is bounded by $2\|u_0\|_{L^2}^2$, by Cauchy--Schwarz and the conservation
of the $L^2$ norm, and we conclude as in the proof of the main theorem. Finally, using once again that $\mathbb{E}\| u_0\|_{L^2}^2 \le \tilde C N$, and dividing the final bound \eqref{eq:exp-decomp} by $N$, we obtain
Theorem~\ref{thm:moment}.
\end{proof}

\subsection{Bound on the first order term $\tilde{\mathcal{T}}_1$}\label{sec:base-case}
It remains to prove Proposition \ref{prop:T_j-bd}. We proceed by induction on $j$. As $\tilde{\mathcal T}_0$ is the identity, we initialize at $j=1$.
We recall that the first order term is given by 
$$\tilde{\mathcal{T}}_1(0, 4t) = -i\epsilon\int_{0}^{4t}\Pi_{\ge s/t_N} (e^{-isD}u_0)\Pi_{\ge s/t_N} ds.$$ 
The treatment of higher-order terms will require bounds on this term for dyadic partitions of~$[0,4t]$ hence we more generally consider approximating 
\begin{equation}\label{eq:T_1}
\tilde{\mathcal{T}}_1(a,b) =  -i\epsilon \int_a^b \Pi_{\ge s/t_N} (e^{-isD}u_0)\Pi_{\ge s/t_N}ds,
\end{equation}
where $[a,b] \subset [0, 4t]$.
We split the proof into two parts, first the simplest case where the input argument only contains  high frequencies, then the case of lower frequencies, each requiring a different probabilistic argument.

\begin{proposition}[High frequency argument for $\tilde{\mathcal{T}}_1(a,b)$]\label{prop:high-T_1}
For $N \ge 2$ and $[a,b] \subset[0,4t]$ we have
\begin{equation}\label{eq:T_1-high}
\tilde{\mathcal{T}}_1(a,b) \Pi_{\ge 3N} = -i\epsilon \int_{a}^b (e^{-isD}u_0)ds\Pi_{\ge 3N}
\end{equation}
and for any $A \ge 1$,
\begin{equation}\label{eq:high-T_1}
\| \tilde{\mathcal{T}}_1(a,b)\Pi_{\ge 3N}\| \le 10 A \epsilon \sqrt{b-a} \|\phi\|_{L^\infty} \sqrt{\log N}
\end{equation}
holds with probability at least $1 - e^{-2 A^2}$.
\end{proposition}

\begin{proof}
First, we obtain \eqref{eq:T_1-high} by noting that for $s\in [0,4t]$ we have $s/t_N \le 4t/t_N =2N$,
hence
\[
\Pi_{\ge \frac{s}{t_N}} \Pi_{\ge j'N} = \Pi_{\ge j'N}, \quad j' \in \{ 2,3 \}
\]
and as $u_0$ is of compact support in $[-N,N]$ in Fourier space,
\[
(e^{-isD}u_0)\Pi_{\ge 3N} = \Pi_{\ge 2N}(e^{-isD}u_0)\Pi_{\ge 3N}.
\]
Thus,
\[
\frac{i}{\epsilon}\tilde T_1(a,b) \Pi_{\ge 3N} = \int_a^b \Pi_{\ge \frac{s}{t_N}}(e^{-isD}u_0)\Pi_{\ge 3N}ds = \int_a^b \Pi_{\ge 2N}(e^{-isD}u_0)\Pi_{\ge 3N}ds
= \int_a^b (e^{-isD}u_0)ds\Pi_{\ge 3N}.
\]

Next, to prove \eqref{eq:high-T_1} we let
\[
g(x) := \epsilon \int_{a}^{b} (e^{-isD}u_0)(x)ds = \epsilon\sum_{\ell=-N}^{N} \eta_\ell \frac{\phi(\ell/N)}{\sqrt{2\pi N}}  \int_{a}^b e^{-is\ell/N} ds e^{ix\ell/N},
\] 
and, observing that $\|\tilde T_1(a,b) \Pi_{\ge 3N}\|\le \|g\|_{L^\infty}$, we
show that $\|g\|_{L^\infty(\mathbb{T}_N)}$ satisfies the bound in~\eqref{eq:high-T_1}. For each $x \in \mathbb{T}_N$, $g(x)$ is mean-zero real Gaussian random variable with variance
\begin{align*}
\sigma^2 = \mathbb{E}|g(x)|^2 &= 2\epsilon^2 \sum_{\ell = 1}^{N} \left|\frac{(e^{-ib\ell/N}-e^{-ia\ell/N})}{\ell/N}\right|^2\frac{|\phi(\ell/N)|^2}{2\pi N}\\
&\le 2\epsilon^2 \frac{\| \phi\|_{\ell^{\infty}}^2}{2\pi N} \sum_{\ell = 1}^{N}\min\left(\frac{2N}{\ell}, b-a\right)^2 \\
&\le 2\epsilon^2\frac{\| \phi\|_{\ell^{\infty}}^2}{2\pi N} \left( \sum_{\ell>\frac{2N}{b-a}}\left(\frac{2N}{\ell}\right)^2 + \sum_{\ell \le \frac{2N}{b-a}} (b-a)^2 \right)\\
&\le \frac{8 \| \phi\|_{\ell^\infty}^2}{2\pi}\epsilon^2  (b-a).
\end{align*}
To control $\|g\|_{L^\infty(\mathbb{T}_N)}$, we note that $y\mapsto g(Ny)$ is a trigonometric polynomial of degree at most $N$. Bernstein's inequality \cite[Chapter 5, Theorem 5.1.1]{BorweinErdelyi1995} for trigonometric polynomial states that
\[
\|\partial_x g(x)\|_{L^\infty(\mathbb{T}_N)} = \frac 1N \|\partial_y g(Ny)\|_{L^\infty(\mathbb{T})} \le \|g(Ny)\|_{L^\infty(\mathbb{T})}= \|g(x)\|_{L^\infty(\mathbb{T}_N)}
\]
implying that on a uniform grid $G \subset [-N\pi, N\pi]$ of step size $h = 1$ (and $\lceil 2\pi N \rceil$ points),
\[
\|g\|_{L^\infty(\mathbb{T}_N)} \le \max_{x_j \in G} |g(x_j)| +\frac12 \|\partial_x g\|_{L^\infty(\mathbb{T}_N)}\le \max_{x_j \in G} |g(x_j)| +\frac12 \|g\|_{L^\infty(\mathbb{T}_N)},
\]
hence
\[
\|g\|_{L^\infty(\mathbb{T}_N)} \le 2 \max_{x_j \in G} |g(x_j)|.
\]
Applying a union bound over $G$ gives, for any $r > 0$,
\[
\mathbb{P}\left( \max_{x_j \in G} |g(x_j)| > r \right) \le \sum_{x_j\in G} \mathbb{P}\left(|g(x_j)| > r \right)\le 2  \lceil2\pi N\rceil \exp\left(-\frac{r^2}{2\sigma^2}\right).
\]
Choosing $r = 4A \sigma \sqrt{\log N}$ for $A \ge 1$ and $N\ge 2$ yields
\[
\mathbb{P}\left( \max_{x_j \in G} |g(x_j)| > r \right) \le 14\, N^{1 - 8A^2} \le e^{-2 A^2}.
\]
Thus, with probability at least $1 - e^{-2 A^2}$:
\[
\| \tilde T_1(a,b)\Pi_{\ge 3N}\| \le \| g \|_{L^\infty}\le 2r = 8 A \sigma \sqrt{\log N}
\le 10 A \epsilon \sqrt{b-a}\, \|\phi\|_{L^\infty} \sqrt{\log N},
\]
which concludes the proof.
\end{proof}

It remains to estimate $\tilde{\mathcal{T}}_{1}(a,b) \Pi_{\le 3N}$, the low frequency part. As we cannot remove the projections $\Pi_{\ge s/t_N}$ in this case and use the Toeplitz structure of the matrix, we need a more subtle probabilistic argument. On the other hand, the operator has the advantage of having finite rank, which allows us to employ random matrix techniques, namely  the non-commutative Khintchine inequality of Pisier and Lust-Piquard \cite{PLP-91},
which we recall below, stated in a convenient form.

\begin{theorem}[Non-commutative Khintchine Inequality]
\label{thm:nck}
Let $m\in\mathbb{N}$ and for $1\leq \ell\leq m$ let $B_{\ell} : \mathcal{H} \to \mathcal{H}_{M}$ be linear maps from a (possibly infinite dimensional) Hilbert space $\mathcal{H}$ into a Hilbert space $\mathcal{H}_M$ with dimension $M$.
Then let $X$ be the random matrix
\[
X = \sum_{\ell=1}^m g_{\ell} B_{\ell}
\]
where $g_{\ell}$ are independent Gaussian random variables.  Defining
\[
\Sigma^2 := \max\bigg\{\|\sum_{\ell=1}^m B_{\ell}^*B_{\ell}\|_{\mathcal{H}\to\mathcal{H}},
\|\sum_{\ell=1}^m B_{\ell} B_{\ell}^*\|_{\mathcal{H}_M\to\mathcal{H}_M}\bigg\},
\]
there exists an absolute constant $c > 0$ such that for all $A \ge 1$,
\begin{equation}
\label{eq:NCK-general}
\mathbb{P}(\|X\|_{\mathcal{H}\to\mathcal{H}_M} > A \sqrt{\log M}  \Sigma) \leq \exp(-cA^2).
\end{equation}
\end{theorem}
This version of the non-commutative Khintchine inequality follows from
the trace norm inequality version stated for example by van Handel~\cite[Theorem 3.2]{VH-17}.
We note that $\Sigma^2 \leq \sum_{\ell} \|B_{\ell}\|_{\mathcal{H}\to\mathcal{H}_M}^2$, which is a sufficient bound for our purposes.

The above inequality together with the oscillatory integral in $\tilde{\mathcal{T}}_1$, allows us to obtain the desired square-root improvement, as shown in the next proposition.
\begin{proposition}[Low frequency argument for $\tilde{\mathcal{T}}_1(a,b)$]\label{prop:low-T1}
Let $N\ge 2$.  We have 
\begin{equation}\label{eq:T-1_low}
\tilde{\mathcal{T}}_1(a,b) = \sum_{\ell = -N}^{N} \eta_\ell B_\ell, \quad \text{with }\quad B_\ell = -i\epsilon \frac{\phi(\ell/N)}{\sqrt{2\pi N}} \int_a^b \Pi_{\ge s/t_N} e^{-is\ell/N}e^{i\ell x/N}  \Pi_{\ge s/t_N} ds.
\end{equation}
Above, $e^{i\ell x/N}$ is the multiplication operator by $e^{i\ell x/N}$, which is equivalent to the Fourier shift operator $S^\ell$.
For any $A\ge 1$
\[
\|\tilde{\mathcal{T}}_1(a,b)  \Pi_{\le 3N} \| \le CA \sqrt{b-a}\,\epsilon \| \phi\|_{L^\infty} \sqrt{\log(N)}
\]
holds with probability at least $1 - \exp(-c A^2)$, where $C, c > 0$ are absolute constants.
\end{proposition}
\begin{proof}
First, we obtain the identity \eqref{eq:T-1_low} by simply plugging $u_0 = \sum_{\ell= -N}^N  \eta_\ell \frac{\phi(\ell/N)}{\sqrt{2\pi N}}e^{i\ell x/N}$ in~\eqref{eq:T_1}.
Then, for $f\in L^2_{+}$, mapping $B_\ell f$ in Fourier space and using the fact that
$\widehat{e^{ix\ell/N} \Pi_{\ge s/t_N}f}(m) = \widehat{f}(m-\ell)\mathbbm{1}_{m-\ell \ge s/t_N}$ gives
\begin{align*}
\widehat{B_\ell f}(m) &= \frac{-i\epsilon}{\sqrt{2\pi N}} \phi(\ell/N) \widehat{f}(m-\ell) \int_a^b \mathbbm{1}_{m\ge s/t_N} e^{-is\ell/N} \mathbbm{1}_{ m-\ell \ge s/t_N} ds\\
&= \frac{-i\epsilon}{\sqrt{2\pi N}} \phi(\ell/N) \widehat{f}(m-\ell) \frac{e^{-i b_{m,\ell} \ell/N}-e^{-i a \ell/N}}{-i\ell/N},
\end{align*}
where $b_{m,\ell}:= \max\big(a,\min(b,mt_N,(m-\ell)t_N)\big)$. Thus by summing over $m$ we obtain 
\begin{align*}
\| B_\ell f\|^2 &= \sum_{m} |\widehat{B_\ell f}(m) |^2\\
&\le \frac{\epsilon^2}{2\pi N} \|\phi\|_{L^\infty}^2 \sum_m |\widehat{f}(m-\ell)|^2 \min(2N/|\ell|, b_{m,\ell} -a)^2 \\
&\le  \frac{\epsilon^2}{2\pi N} \|\phi\|_{L^\infty}^2 \min(2N/|\ell|, b -a)^2 \| f\|_{L^2}^2.
\end{align*}
As $f$ is arbitrary, by summing over $\ell$ (and making the similar splitting as performed for the high-frequency case) we obtain
\[
\sum_{\ell=1}^{N}\| B_\ell \|^2 \le \frac{1}{2\pi}  \frac{\epsilon^2}{N} \|\phi\|_{L^\infty}^2 \bigg(\sum_{\ell<2N/(b-a)}(b-a)^2 + \sum_{ \ell>2N/(b-a)} \left( \frac{2N}{\ell} \right)^2 \bigg)\le \frac{8}{2\pi} \epsilon^2 \| \phi\|_{L^\infty}^2(b-a).
\]

Next, since $u_0$ is of compact support over the frequencies $[-N,N]$, we have that 
\[\tilde{\mathcal{T}}_1(a,b)\Pi_{\le 3N} = \Pi_{\le 4N}\tilde{\mathcal{T}}_1(a,b)\Pi_{\le 3N}
\]
 is a finite-rank operator. Thus as $\eta_{-\ell} = \overline{\eta_\ell}$, with $\eta_0 = 0$ and $\eta_\ell$ i.i.d. for $\ell>0$, we split $X = \sum_{\ell=1}^N \eta_\ell B_\ell + \sum_{\ell=1}^N \overline{\eta_\ell} B_{-\ell} $ into independent Gaussian components.
Applying Theorem~\ref{thm:nck}  with the
Hilbert spaces $\mathcal{H} = L^2$, and $\mathcal{H}_M$ its projection by $\Pi_{\le M}$ with $M = 4N$, yields
\[
\| \tilde{\mathcal{T}}_1(a,b)  \Pi_{\le 3N}\|^2 \le 2A^2 \log(N)\Sigma^2 \le 2A^2\log(N) \sum_{\ell=-N}^{N}\|B_\ell \|^2 \le A^2\frac{16}{2\pi}(b-a)\epsilon^2 \| \phi\|_{L^\infty}^2 \log{N}
\]
with probability at least $1-\exp(-cA^2)$, as required.
\end{proof}

By combining both propositions we obtain the desired bound on the first order term, as expressed in the next proposition.
\begin{proposition}\label{prop:T_1}
For any $\tilde A \ge 1$ and $0\le a<b\le 4t$
\[
\| \tilde{\mathcal{T}}_1(a,b)\| \le C_1 \tilde A \epsilon \sqrt{b-a} \sqrt{\log N}
\]
holds with probability at least $1 - e^{-c_1 \tilde{A}^2}$, where $C_1, c_1 > 0$ are absolute constants.
\end{proposition}
\begin{proof}
By the triangle inequality, $\| \tilde{\mathcal{T}}_1(a,b) \| \le \| \tilde{\mathcal{T}}_1(a,b) \Pi_{\le 3N} \| + \| \tilde{\mathcal{T}}_1(a,b) \Pi_{\ge 3N} \|$.
Applying Proposition~\ref{prop:low-T1} to the first term and Proposition~\ref{prop:high-T_1} to the second, each term is bounded by $C \tilde{A} \epsilon \sqrt{b-a} \|\phi\|_{L^\infty} \sqrt{\log N}$ with probability at least $1 - e^{-c \tilde{A}^2}$, for $\tilde{A}\ge 1$. A union bound yields that both bounds hold simultaneously with probability at least $1 - 2 e^{-c \tilde{A}^2} \ge 1 - e^{-c_1 \tilde{A}^2}$, completing the proof with $C_1 = 2C \| \phi\|_{L^\infty}$.
\end{proof}

\begin{rem}\label{rem:T-1-small-interval}
We note that when $b-a\le 1$, Proposition \ref{prop:T_1} holds using a much simpler argument as $b-a \le \sqrt{b-a}$ in this case. More precisely, using the same probabilistic argument as in the proof of Proposition \ref{prop:high-T_1}, we have that for all $A\ge 1$, $\| u_0\|_{L^\infty} \le AC\|\phi\|_{L^\infty}\sqrt{\log N}$, with probability $1-e^{-cA^2}$, where $c>0$ is an absolute constant. Hence, on this high probability event, 
\[ \| \tilde{\mathcal{T}}_1(a,b)\| \le C_1 A \epsilon (b-a) \sqrt{\log N} \le C_1 A \epsilon \sqrt{b-a} \sqrt{\log N}.
\]
 We will use this in the next section, in order to apply the probabilistic argument of Proposition \ref{prop:T_1} only a finite number of times, when the dyadic intervals of $[0,4t]$ are of length greater than one.
\end{rem}

\subsection{Bounds on the Higher-Order Terms $\tilde{\mathcal{T}}_j$}\label{sec:higher-T-j}

For any integer $j \ge 0$ and $0\le a<b$, we consider the operator
\begin{equation}\label{eq:T_j_def}
\tilde{\mathcal{T}}_j(a,b) = (-i\epsilon)^j \int_{a < s_1 < \dots < s_j < b} V_N(s_j) \dots V_N(s_1) \, ds_1 \dots ds_j,
\end{equation}
where $V_N(s) = \Pi_{\ge s/t_N} (e^{-isD} u_0) \Pi_{\ge s/t_N}$, with the convention that $\tilde{\mathcal{T}}_0(a,b) =\Id$.
By Proposition \ref{prop:tilde-T_j}, the $j$-th term of the Dyson series is
$\tilde{\mathcal{T}}_j = \tilde{\mathcal{T}}_j(0,2t(j+1))$. We first bound $\tilde{\mathcal{T}}_j(a,b)$ on the dyadic
subintervals of $[0,4t]$ (Proposition \ref{prop:Tj_bound}). We then deduce a bound on $\tilde{\mathcal{T}}_j(0,2t(j+1))$
which is uniform in $j$ (Proposition \ref{prop:Tj_uniform}), using the product rule and the fact that the norm of
$\tilde{\mathcal{T}}_j(a,b)$ is invariant under translations of $[a,b]$ by multiples of $t_N$ (Lemma \ref{lem:covariance}).
Throughout this section $t\le \epsilon^{-2}$, and we recall that $t_N = 2t/N$ with $N\in\mathbb{N}$.

\begin{definition}\label{def:omega}
For $A\ge 1$ we define $\Omega$  as the event  where
\begin{equation}\label{eq:u-0-infty}
\| u_0\|_{L^\infty}\le A C \| \phi\|_{L^\infty} \sqrt{\log N}
\end{equation}
and for all $\ell \ge 0$ and $1\le n\le 2^\ell$,
\begin{equation}\label{eq:T-1-omega}
\| \tilde{\mathcal{T}_1}(a_{n,\ell}, b_{n,\ell})\| \le AC_1 \sqrt{\frac{4t}{2^\ell}} \epsilon \log (N/\epsilon),
\end{equation}
with $a_{n,\ell}:= \frac{n-1}{2^\ell}4t$ and $b_{n,\ell}:=\frac{n}{2^\ell}4t$. 
\end{definition}
\begin{proposition}\label{prop:omega-prob}
Let $N\ge 3$, $0<\epsilon\le 1$ and $t\le \epsilon^{-2}$. For all $A\ge 1$,
\[
\mathbb{P} (\Omega) \ge 1-e^{-cA^2},
\]
where $c>0$ is an absolute constant.
\end{proposition}
\begin{proof}
First, for each $x$, $u_0(x)$ is a mean-zero real Gaussian random variable with variance
$\sigma_0^2 \le \|\phi\|_{L^\infty}^2$, and $u_0$ is a trigonometric polynomial of degree at most $N$. The argument in the
proof of Proposition \ref{prop:high-T_1}, applied to $u_0$ in place of $g$ with $r=4A\sigma_0\sqrt{\log N}$, gives
$\|u_0\|_{L^\infty}\le 2r \le 8A\|\phi\|_{L^\infty}\sqrt{\log N}$ with probability at least $1-e^{-2A^2}$, that is, \eqref{eq:u-0-infty} fails with probability at most~$e^{-2A^2}$.

Next, let $I:=\lceil \log_2 \frac{2}{\epsilon^2} \rceil$. We obtain the second estimate \eqref{eq:T-1-omega} for $0\le \ell \le I$ by applying $(2^{I+1} - 1)$~times Proposition \ref{prop:T_1}, on each of the dyadic intervals $[a_{n,\ell}, b_{n,\ell}]$. On the other hand for $\ell> I$, the dyadic intervals $[a_{n,\ell}, b_{n,\ell}]$ are all of length smaller than one (as $\frac{4t}{2^{I+1}}\le 1$, for $t\le \epsilon^{-2}$), and hence \eqref{eq:T-1-omega} follows from \eqref{eq:u-0-infty} via Remark \ref{rem:T-1-small-interval}. 
Applying a union bound over all these dyadic intervals ensures that 
\[
\mathbb{P}(\Omega^{c})\le e^{-2A^2} + 2^{I+1}e^{-c_1\tilde A^2}\le  e^{-2A^2}  + 8\epsilon^{-2}(\epsilon/N)^{3A^2}\le e^{-A^2/4},
\]
 with $\tilde A = A\sqrt{\frac{3}{c_1} \log( \frac{N}{\epsilon})}$, $N\ge 3$ and $\epsilon\le 1$.
 \end{proof}

 All subsequent estimates for $j \ge 2$ are deterministic pathwise bounds on $\Omega$.
\newline

To bound the higher iterates we crucially rely on the product structure of $\tilde{\mathcal{T}}_j(a,b)$, as detailed in the next lemma.

\begin{lemma}[Product rule]
\label{lem:product_rule}
For any $j \ge 0$, $0\le a<b$ and $m \in [a,b]$, we have
\begin{equation}\label{eq:product_rule}
\tilde{\mathcal{T}}_j(a,b) = \sum_{j'=0}^j \tilde{\mathcal{T}}_{j'}(m, b) \tilde{\mathcal{T}}_{j-j'}(a, m).
\end{equation}
\end{lemma}

\begin{proof}
By definition, the integration domain in \eqref{eq:T_j_def} is the simplex $\{ a \le s_1 \le \dots \le s_j \ge b \}$. For any $m \in [a,b]$, we partition this simplex into $j+1$ disjoint regions depending on the position of $m$ relative to the variables $s_1, \dots, s_j$, using the identity
\[
1 = \sum_{j'=0}^j \mathbbm{1}_{m \in [ s_{j'}, s_{j'+1})},
\]
where $s_0 = a$ for $j'=0$ and $s_{j+1} = b$ for $j'=j$. Inserting this decomposition into \eqref{eq:T_j_def} gives
\begin{align*}
\tilde{\mathcal{T}}_j(a,b) &= (-i\epsilon)^j \sum_{j'=0}^j \int_{a < s_1 < \dots < s_j \le b} \mathbbm{1}_{m \in [ s_{j'}, s_{j'+1}]} V_N(s_j) \dots V_N(s_1) \, ds_j \dots ds_1 \\
&= \sum_{j'=0}^j \left( (-i\epsilon)^{j'} \int_{m < s_{j'+1} < \dots < s_j < b} V_N(s_j) \dots V_N(s_{j'+1}) \, ds_{j'+1} \dots ds_j \right) \\
&\qquad \qquad \times \left( (-i\epsilon)^{j-j'} \int_{a < s_1 < \dots < s_{j'} < m} V_N(s_{j'}) \dots V_N(s_1) \, ds_1 \dots ds_{j'} \right).
\end{align*}
Recognizing the two integral factors as $\tilde{\mathcal{T}}_{j'}(m,b)$ and $\tilde{\mathcal{T}}_{j-j'}(a,m)$ yields \eqref{eq:product_rule}.
\end{proof}

\subsubsection{Bound for the Second-Order Term ($j=2$)}

Using Lemma \ref{lem:product_rule} with a dyadic splitting, we control $\tilde{\mathcal{T}}_2(a,b)$ by iterating the $j=1$ operator bound down to fine scales and bounding the residual using the $L^\infty$ bound \eqref{eq:u-0-infty}.

\begin{lemma}[Bound on $\tilde{\mathcal{T}}_2$]
\label{lem:T2_bound}
Let $N \ge 3$  and $ \ell \ge 0$, $1\le n\le 2^\ell$
and let $a_{n,\ell}:= \frac{n-1}{2^\ell}4t$ and $b_{n,\ell}:=\frac{n}{2^\ell}4t$ with   $0\le t\le \epsilon^{-2}$, then
\[
\| \tilde{\mathcal{T}}_2(a_{n,\ell},b_{n,\ell}) \| \le A^2 C_2^2 \epsilon^2 (b_{n,\ell}-a_{n,\ell}) (\log N/\epsilon)^4
\]
holds on the event $\Omega$ from Definition \ref{def:omega}, where $C_2 > 0$ is an absolute constant.
\end{lemma}

\begin{proof}
We have $a_{n,\ell}=a_{2n-1,\ell+1}$ and $b_{n,\ell}=b_{2n,\ell+1}$.
Applying Lemma~\ref{lem:product_rule} with $m = \frac{a_{n,\ell}+b_{n,\ell}}{2} = a_{2n,\ell+1} = b_{2n-1,\ell+1}$ and $\tilde{\mathcal{T}}_0 = Id$, we split $\tilde{\mathcal{T}}_2(a_{n,\ell},b_{n,\ell})$ into
\begin{equation*}
\begin{aligned}
\tilde{\mathcal{T}}_2(a_{n,\ell},b_{n,\ell}) &= \tilde{\mathcal{T}}_2\left(a_{n,\ell}, m\right) + \tilde{\mathcal{T}}_2\left(m, b_{n,\ell}\right) 
+ \tilde{\mathcal{T}}_1\left(m, b_{n,\ell}\right) \tilde{\mathcal{T}}_1\left(a_{n,\ell}, m\right).
\end{aligned}
\end{equation*}
As $[a_{n,\ell},m]$ and $[m, b_{n,\ell}]$ are dyadic subintervals at level $\ell+1$, and 
by the bound \eqref{eq:T-1-omega} on  $\tilde{\mathcal{T}}_1$ we have that
\[
\left\| \tilde{\mathcal{T}}_1\left(m, b_{n,\ell}\right) \tilde{\mathcal{T}}_1\left(a_{n,\ell}, m\right) \right\| \le A^2C_1^2 \epsilon^2 \frac{b_{n,\ell}-a_{n,\ell}}{2}  \log (N/\epsilon)^2
\]
holds on $\Omega$.
Iterating this binary subdivision $I \in \mathbb{N}$ times divides $[a_{n,\ell},b_{n,\ell}]$ into $2^I$ equal subintervals of length $\frac{b_{n,\ell}-a_{n,\ell}}{2^I}$. At level $r \in \{0, 1, \dots, I-1\}$, there are $2^r$ midpoints splitting intervals of length $\frac{b_{n,\ell}-a_{n,\ell}}{2^r}$. Summing the terms involving $\tilde{\mathcal{T}}_1$ generated by applying Lemma \ref{lem:product_rule} $r$ times gives:
\[
2^r \cdot A^2C_1^2 \epsilon^2 \frac{b_{n,\ell}-a_{n,\ell}}{2^{r+1}}  \log (N/\epsilon)^2 = \frac{A^2}{2} C_1^2 \epsilon^2 (b_{n,\ell}-a_{n,\ell})  \log (N/\epsilon)^2.
\]
Summing over all $I$ levels of subdivision yields:
\begin{equation*}
\begin{aligned}
\| \tilde{\mathcal{T}}_2(a_{n,\ell},b_{n,\ell}) \| &\le \frac{I}{2} A^2C_1^2 \epsilon^2 (b_{n,\ell}-a_{n,\ell})  \log (N/\epsilon)^2 \\
&\qquad + \sum_{k=1}^{2^I} \left\| \tilde{\mathcal{T}}_2\left(a_{n,\ell}+ \frac{k-1}{2^I}(b_{n,\ell}-a_{n,\ell}), a_{n,\ell}+ \frac{k}{2^I}(b_{n,\ell}-a_{n,\ell})\right) \right\|.
\end{aligned}
\end{equation*}
To bound the second term corresponding to the $2^I$ remaining diagonal terms, we use the fact that $(e^{-isD}u_0)f = e^{-isD}(u_0 e^{isD}f)$ and hence 
\[
\| (e^{-isD}u_0)f\| = \| u_0 e^{isD}f\| \le \| u_0\|_{\infty}\|f\|,
\] 
which gives $\|V_N(s)\|_{L^2 \to L^2} \le \|u_0\|_{L^\infty}$. Hence, using \eqref{eq:u-0-infty}, on the same high-probability event $\Omega$, we have 
\begin{align*}
\sum_{k=1}^{2^I} \left\|  \tilde{\mathcal{T}}_2\left(a_{n,\ell}+ \frac{k-1}{2^I}(b_{n,\ell}-a_{n,\ell}), a_{n,\ell}+ \frac{k}{2^I}(b_{n,\ell}-a_{n,\ell})\right) \right\| 
&\le  2^I\epsilon^2 \|u_0\|_{L^\infty}^2\left(\frac{b_{n,\ell}-a_{n,\ell}}{2^I}\right)^2 \\
&\le  A^2C^2  \epsilon^2 \log(N) \frac{(b_{n,\ell}-a_{n,\ell})^2}{2^{I}}.
\end{align*}
Choosing $I = \lceil \log_2 \epsilon^{-2} \rceil$ and recalling that $b_{n,\ell}-a_{n,\ell} \le 4\epsilon^{-2}$, we have $\frac{\epsilon^2}{4}\frac{(b_{n,\ell}-a_{n,\ell})^2}{2^I} \le \frac{\epsilon^4}{4}(b_{n,\ell}-a_{n,\ell})^2\le \epsilon^2(b_{n,\ell}-a_{n,\ell})$, so the diagonal remainder is bounded by $16A^2C^2\epsilon^2(b_{n, \ell}-a_{n,\ell})\log N$. Combining terms and using that $\frac{I}{2} \le \log(N/\epsilon)^2$ yields:
\[
\| \tilde{\mathcal{T}}_2(a_{n,\ell},b_{n,\ell}) \| \le A^2C_2^2 \epsilon^2 (b_{n,\ell}-a_{n,\ell})  (\log N/\epsilon)^4,
\]
with $C_2^2 := C^2 + 16C_1^2$. 

\end{proof}

\subsubsection{Bounds for Higher-Order Terms ($j \ge 3$)}

For higher-order terms $j \ge 3$, we similarly iterate the product rule, this time yielding a geometrically converging series for the diagonal terms.

\begin{proposition}[Bound on $\tilde{\mathcal{T}}_j$ for  all $j$]
\label{prop:Tj_bound}
Let $j \ge 1$, $N \ge 2$ and let $a_{n,\ell}:= \frac{n-1}{2^\ell}4t$ and $b_{n,\ell}:=\frac{n}{2^\ell}4t$ with $ \ell \ge 0$, $1\le n\le 2^\ell$  and $t\le \epsilon^{-2}$. We have that
\begin{equation}\label{eq:Tj_bound}
\| \tilde{\mathcal{T}}_j(a_{n,\ell},b_{n,\ell}) \| \le \left( C_j A \epsilon \sqrt{b_{n,\ell}-a_{n,\ell}}\log (N/\epsilon)^2 \right)^j
\end{equation}
holds on the event $\Omega$ from Definition \ref{def:omega}, where $C_1$ and $C_2$ are defined in Proposition \ref{prop:T_1} and Lemma \ref{lem:T2_bound}, and where $C_j > 0$ is the non-decreasing sequence defined inductively for $j \ge 3$ by
\[
C_j = \max\left\{ C_{j-1}, C_{j-1} \left( \frac{j-1}{2^{j/2} - 2} \right)^{1/j}\right\}
\]
and satisfies $C_{\infty} = \max_{j\ge 1} C_j <+\infty$.
\end{proposition}

\begin{proof}
The cases $j=1$ and $j=2$ follow from \eqref{eq:T-1-omega} and Lemma \ref{lem:T2_bound}. We proceed by induction on $j\ge 3$. 
Assume that \eqref{eq:Tj_bound} holds for all $1 \le j' < j$ with constants $C_{j'}$. Splitting $\tilde{\mathcal{T}}_j(a_{n,\ell},b_{n,\ell})$ at the midpoint $m = \frac{a_{n,\ell}+b_{n,\ell}}{2}$, using Lemma~\ref{lem:product_rule} and the fact that $\tilde{\mathcal{T}}_0 = \Id$, we have
\begin{align*}
\tilde{\mathcal{T}}_j(a_{n,\ell},b_{n,\ell}) &= \tilde{\mathcal{T}}_j\left(a_{n,\ell}, m\right) + \tilde{\mathcal{T}}_j\left(m, b_{n,\ell}\right)  \\
&\qquad + \sum_{j'=1}^{j-1} \tilde{\mathcal{T}}_{j'}\left(m, b_{n,\ell}\right) \tilde{\mathcal{T}}_{j-j'}\left(a_{n,\ell}, m\right).
\end{align*}
By the induction hypothesis we have
\begin{align*}
\sum_{j'=1}^{j-1}\left\| \tilde{\mathcal{T}}_{j'}\left(m, b_{n,\ell}\right) \tilde{\mathcal{T}}_{j-j'}\left(a_{n,\ell}, m\right) \right\| &\le \sum_{j'=1}^{j-1}\left( C_{j'} A \sqrt{\frac{b_{n,\ell}-a_{n,\ell}}{2}}  \epsilon  \log (N/\epsilon)^2 \right)^{j'} \\
&\qquad \cdot \left( C_{j-j'} A\sqrt{\frac{b_{n,\ell}-a_{n,\ell}}{2}}  \epsilon \log (N/\epsilon)^2 \right)^{j-j'} \\
&\le (j-1)2^{-j/2} \left( C_{j-1} A \sqrt{b_{n,\ell}-a_{n,\ell}}  \epsilon  \log (N/\epsilon)^2 \right)^j,
\end{align*}
where we use the fact that $C_{j'}, C_{j-j'} \le C_{j-1}$. Once again, for $I \in \mathbb{N}$, iterating this binary decomposition $I$ times, we obtain that there are $2^{I}$ midpoint splits on subintervals of length $\frac{b_{n,\ell}-a_{n,\ell}}{2^{I}}$ yielding:
\begin{align*}
\| \tilde{\mathcal{T}}_j(a_{n,\ell},b_{n,\ell}) \| &\le \left( C_{j-1} A \sqrt{b_{n,\ell}-a_{n,\ell}} \epsilon \log (N/\epsilon)^2 \right)^j \frac{(j-1)}{2^{j/2}} \sum_{k = 1}^{I} \left( 2^{1 - j/2} \right)^{k-1} \\
&\qquad + \sum_{k=1}^{2^I} \left\| \tilde{\mathcal{T}}_j(a_{n,\ell} + \frac{k-1}{2^{I}}(b_{n,\ell}-a_{n,\ell}), a_{n,\ell}+\frac{k}{2^I}(b_{n,\ell}-a_{n,\ell})) \right\| \\
&\le \left( C_{j-1} A \sqrt{b_{n,\ell}-a_{n,\ell}} \epsilon \log (N/\epsilon)^2 \right)^j \frac{(j-1)}{2^{j/2} - 2} + 2^{I} \epsilon^{j}\| u_0\|_{L^\infty}^j \left(\frac{b_{n,\ell}-a_{n,\ell}}{2^I}\right)^j
\end{align*}
where we used that for $j \ge 3$, $1 - j/2 \le -1/2 < 0$ and hence the series converges geometrically: $\sum_{k=1}^\infty \left( 2^{1 - j/2} \right)^{k-1} = \frac{2^{j/2}}{2^{j/2} - 2}$. 
Moreover, as the second term in the above is of order $\frac{1}{2^{I(j-1)}}$ it vanishes as $I\to \infty$ yielding
\begin{align*}
 \|\tilde{\mathcal{T}}_j(a_{n,\ell},b_{n,\ell}) \|
\le \left( C_{j-1} A \sqrt{b_{n,\ell}-a_{n,\ell}} \epsilon \log (N/\epsilon)^2 \right)^j \frac{(j-1)}{2^{j/2} - 2} \le \left( C_{j} A\sqrt{b_{n,\ell}-a_{n,\ell}} \epsilon \log (N/\epsilon)^2 \right)^j
\end{align*}
since $C_j \ge C_{j-1} \left( \frac{j-1}{2^{j/2} - 2} \right)^{1/j}$. Finally, $C_{\infty} = \sup_{j\ge 1}C_j$ is finite as $2^{j/2}-2 > j-1$ for all $j\ge 6$, thus the sequence $(C_j)_{j\ge 1}$ is constant for
$j\ge 5$ and
\[C_\infty = C_5 = C_2 \prod_{j=3}^{5} \left( \frac{j-1}{2^{j/2}-2} \right)^{1/j}, 
\] completing the proof.
\end{proof}
Note that the denominator $2^{j/2}-2$ is positive only for $j\ge3$, which is why we needed a separate proof (with a truncated series) for the case $j=2$.

To obtain the estimates for $\tilde{\mathcal{T}}_j$ on the interval $[0,2t(j+1)]$ we need the next lemma.

\begin{lemma}[Translation by multiples of $t_N$]\label{lem:covariance}
Let $W:=US^*$. For all $j\ge 0$, $0\le a<b$ and $m\in\mathbb{N}$,
\begin{equation}\label{eq:covariance}
\tilde{\mathcal{T}}_j(a+mt_N,\, b+mt_N) = (W^*)^m\, \tilde{\mathcal{T}}_j(a,b)\, W^m .
\end{equation}
In particular, $\| \tilde{\mathcal{T}}_j(a+mt_N, b+mt_N) \| = \| \tilde{\mathcal{T}}_j(a,b) \|$.
\end{lemma}
\begin{proof}
Since $S^*S=\Id$ and $SS^*=\Pi_{\ge 1}$ on $L^2_+$, we have $WW^*=\Id$ and $W^*W=\Pi_{\ge 1}$.
Multiplying the commutation identity \eqref{eq:comm-2} on the left by $W^*$ gives
\[
W^* V_N(s) W = \Pi_{\ge 1} V_N(s+t_N) = V_N(s+t_N),
\]
since $V_N(s+t_N) = \Pi_{\ge 1+s/t_N} V_N(s+t_N)$. By induction, $V_N(s+mt_N) = (W^*)^m V_N(s) W^m$, and since
$W^m (W^*)^m = \Id$,
\[
V_N(s_j+mt_N)\cdots V_N(s_1+mt_N) = (W^*)^m\, V_N(s_j)\cdots V_N(s_1)\, W^m .
\]
Integrating over $a<s_1<\dots<s_j<b$ gives \eqref{eq:covariance}. Finally, $\|(W^*)^m X W^m\|\le \|X\|$ for any bounded
operator $X$, and $X = W^m \big( (W^*)^m X W^m \big) (W^*)^m$ gives the reverse inequality.
\end{proof}

We are finally ready to prove Proposition \ref{prop:T_j-bd}, which we recall below.

\begin{proposition}[Uniform bound on $\tilde{\mathcal{T}}_j$]\label{prop:Tj_uniform}
Let $t\le \epsilon^{-2}$. On $\Omega$, for all $j\ge 1$,
\begin{equation}\label{eq:Tj_uniform}
\| \tilde{\mathcal{T}}_j \| = \| \tilde{\mathcal{T}}_j(0,2t(j+1)) \|
\le \left( C_* A\, \epsilon \sqrt{t}\, \log (N/\epsilon)^2 \right)^j ,
\end{equation}
where $C_*:=4\sqrt{2}\, C_\infty$ and $C_\infty := \max_{j\ge 1} C_j = C_5$, with $(C_j)_{j\ge 1}$ the sequence of Proposition~\ref{prop:Tj_bound}.
In particular, \eqref{eq:Tj_uniform} holds simultaneously for all $j\ge 1$ with probability at least $1-e^{-cA^2}$.
\end{proposition}

\begin{proof}
Let $j\ge 1$, $\alpha_\ell := 2t\ell$ for $0\le \ell\le j+1$, and let $C_\infty := \max_{j\ge 1} C_j$ where $(C_j)_{j\ge 1}$ is the sequence of Proposition~\ref{prop:Tj_bound}.

\smallskip
Applying the product structure of Lemma \ref{lem:product_rule} successively at the sampling points $(\alpha_\ell)_{0\le \ell \le j+1}$ yields
\begin{equation}\label{eq:product_blocks}
\tilde{\mathcal{T}}_j(0,2t(j+1)) = \sum_{\substack{p_1,\dots,p_{j+1}\ge 0\\ p_1+\dots+p_{j+1}=j}}
\tilde{\mathcal{T}}_{p_{j+1}}(\alpha_j,\alpha_{j+1}) \cdots  \tilde{\mathcal{T}}_{p_1}(\alpha_0,\alpha_{1}).
\end{equation}
Since $\alpha_\ell = 2t\ell = N\ell t_N$ by taking for each $0\le \ell\le j$, $m = N\ell$ in Lemma \ref{lem:covariance}
gives
\begin{equation}\label{eq:reduction_first_block}
\| \tilde{\mathcal{T}}_j(0,2t(j+1)) \| \le \sum_{\substack{p_1,\dots,p_{j+1}\ge 0\\ p_1+\dots+p_{j+1}=j}}
 \| \tilde{\mathcal{T}}_{p_{j+1}}(0,2t) \| \dots  \| \tilde{\mathcal{T}}_{p_1}(0,2t) \|.
\end{equation}
By Proposition \ref{prop:Tj_bound} (with $[0,2t]=[a_{1,1},b_{1,1}]$), on $\Omega$ we have for all $j'\ge 1$
\[
\| \tilde{\mathcal{T}}_{j'}(0,2t) \| \le \left( C_{\infty} A\, \epsilon \sqrt{2t}\, \log (N/\epsilon)^2 \right)^{j'},
\]
where $\max_{j'\ge 1} C_{j'} \le C_{\infty}$.
 Moreover, the number of terms in \eqref{eq:reduction_first_block} is the number of ways of
writing $j$ as an ordered sum of $j+1$ non-negative integers, namely $\binom{2j}{j} \le 2^{2j}$. Therefore, it follows from \eqref{eq:reduction_first_block} that
\[
\| \tilde{\mathcal{T}}_j(0,2t(j+1)) \| \le \sum_{\substack{p_1,\dots,p_{j+1}\ge 0\\ p_1+\dots+p_{j+1}=j}} \left( C_{\infty} A\, \epsilon \sqrt{2t}\, \log (N/\epsilon)^2 \right)^{j} \le \left( 4\sqrt{2}\, C_\infty A\, \epsilon \sqrt{t}\, \log (N/\epsilon)^2 \right)^j,
\]
concluding the proof.
\end{proof}

\section*{Statements and declarations}

{\bf Acknowledgements.} The work of Y.A.B. was funded by the National Science Foundation through the award
DMS-2401858, during her NSF postdoc at MIT. 
F.H. was funded by the NSF grant DMS-26l06659.
G.S. was funded by the NSF grant DMS-2306378 and the Simons Foundation through the Simons Collaboration Grant on Wave Turbulence. All three authors warmly thank the Simons Collaboration on Wave Turbulence for its support and annual meetings.

{\bf About the use of AI.} All the mathematical ideas and proof techniques presented here were written and thought of without the use of an LLM or generative AI. The only usage of AI was for simplifying our original proof of Proposition \ref{prop:Tj_uniform} and proofreading.

\bibliography{refs}

\end{document}